\documentclass[11pt]{article}

\usepackage{amsmath,amssymb,amsthm}
\usepackage[shortlabels]{enumitem}
\usepackage{hyperref}
\hypersetup{colorlinks=true, linkcolor=blue, citecolor=blue}

\newtheorem{lemma}{Lemma}[section]
\newtheorem{remark}[lemma]{Remark}

\newtheorem{theorem}[lemma]{Theorem}

\newtheorem{proposition}[lemma]{Proposition}

\numberwithin{equation}{section}

\newcommand{\E}{\mathbb{E}}
\newcommand{\R}{\mathbb{R}}
\DeclareMathOperator*{\argmin}{arg\,min}

\hypersetup{
	pdftitle  = {Mean-Field Linear-Quadratic Control with Input Constraints},
	pdfauthor = {Juan Li, Xun Li, Yanwei Li, and Sheng Luo}
}

\begin{document}

\title{Mean-Field Linear-Quadratic Control with Input Constraints\thanks{
  Juan Li is supported by the Key R\&D Program of Shandong Province, China (No.~2026CXPT234),
  the Natural Science Foundation of Shandong Province (No.~ZR2023ZD35), the National Natural
  Science Foundation of China (Nos.~W2511002 and 12031009), and the National Key R\&D Program
  of China (No.~2018YFA0703900).
  Yanwei Li is supported by the Major Program of the National Natural Science
  Foundation of China (Grant No.~12595294).
  Sheng Luo is supported by No. ITEAHMZ002402.}}

\author{Juan Li$^{1,2}$,\,\, Xun Li$^{3}$,\,\, Yanwei Li$^{4}$,\,\, Sheng Luo$^{5}$\\[4pt]
	{\small $^{1}$School of Mathematics and Statistics, Shandong University, Weihai 264209, P.~R.~China.}\\
	{\small $^{2}$Research Center for Mathematics and Interdisciplinary Sciences,}\\
	{\small Shandong University, Qingdao 266237, P.~R.~China.}\\
	{\small $^{3}$Department of Applied Mathematics, The Hong Kong Polytechnic University,}\\
	{\small Hong Kong, P.~R.~China.}\\
	{\small $^{4}$School of Mathematical Sciences, Peking University, Beijing 100871, P.~R.~China.}\\
	{\small $^{5}$School of Computer Science and Technology, Harbin Institute of Technology,}\\
	{\small Weihai 264209, P.~R.~China.}\\[2pt]
	{\footnotesize\textit{E-mails: juanli@sdu.edu.cn, li.xun@polyu.edu.hk, liyanwei@math.pku.edu.cn, luosheng@hit.edu.cn}}\\
	{\footnotesize\textit{Corresponding authors: Xun Li, Yanwei Li, and Sheng Luo.}}
}

\date{\today}
\maketitle

\textbf{Abstract}.
We study a mean-field linear-quadratic control problem with a scalar state and controls taking values in a closed convex cone.
Both the dynamics and the cost depend on the state and its expectation.
By fixing the expectations of the optimal state and its adjoint, we construct an auxiliary constrained problem without mean-field terms that has the same optimal control.
The linear terms in the auxiliary problem generally break the quadratic
homogeneity used by Hu and Zhou
[\emph{SIAM J. Control Optim.}, 44 (2005), pp.~444--466]
to determine the form of the value function.
We develop a new approach to this nonhomogeneous problem based on a one-sided invariance property of the closed-loop state.
Under suitable sign conditions, we construct a deterministic threshold $z_s$ and prove that once the state lies at or below the threshold, it remains in that region until the terminal time.
This one-sided invariance allows us to verify the variational inequality for the auxiliary control and to decouple the optimal control from the adjoint processes in the original problem.
The optimal feedback control is $u_s^*=K_s(z_s-X_s^*)^+$, where $K_s$ is determined by a scalar Riccati-type equation and the threshold $z_s$ is determined by a deterministic system of ordinary differential equations with initial and terminal conditions.
The same system yields a representation of the value function.
As a financial application, we derive the optimal mean--variance portfolio under no-shorting constraints.



\section{Introduction}

In classical stochastic linear-quadratic (LQ) control, Riccati equations provide a standard way to derive optimal feedback controls. One financial application is mean--variance portfolio selection, introduced by Markowitz \cite{M1952} and formulated as a stochastic LQ problem in continuous time by Zhou and Li \cite{ZL2000}. In this application, the variance of terminal wealth introduces the square of its expectation into the cost. If short selling is prohibited, the amount invested in each stock must also be nonnegative. These two features motivate our study of mean-field LQ control with a scalar state and cone constraints. Our aim is to express the optimal control directly in terms of time,
the current state, and its law.

For stochastic LQ problems without mean-field terms, Hu and Zhou \cite{HZ2005} obtained explicit representations of the optimal control and the value under conic input constraints and random coefficients. Their argument uses quadratic homogeneity to determine the form of the value function separately on the positive and negative half-lines. Wu, Gao, Lu and Li \cite{WGLL2020} also used a state separation argument to obtain a piecewise affine optimal control for a class of problems with linear input constraints. In our problem, the linear terms in the cost generally break quadratic homogeneity. Even after the mean-field quantities are fixed, the auxiliary state equation can contain an additive drift term and the cost can contain linear state terms. We develop a new approach in which the threshold separating the two control regions is determined as part of the solution. A one-sided invariance property of the closed-loop state then allows us to verify the optimal feedback directly from the variational inequality.

One approach to mean-field stochastic control is based on the stochastic maximum principle. Buckdahn, Djehiche, Li and Peng \cite{BDLP2009} studied mean-field backward stochastic differential equations through a particle approximation. Equations of this type arise naturally as adjoint equations in mean-field control. Andersson and Djehiche \cite{AD2011}, Buckdahn, Djehiche and Li \cite{BDL2011} and Li \cite{L2012} established stochastic maximum principles under different assumptions. Using dynamic programming, Pham and Wei \cite{PW2018} derived a Bellman equation on the space of probability measures and obtained explicit solutions in the LQ case.

For unconstrained mean-field LQ problems, Yong \cite{Y2013} used two Riccati equations to decouple the state and adjoint equations and obtained a feedback in terms of the current state and its expectation. Li, Sun and Yong \cite{LSY2016} and Sun \cite{S2017} further studied closed-loop and open-loop solvability, respectively. Under input constraints, even a quadratic minimization can lead to a nonlinear relation between the optimal control and the adjoint processes. This makes it harder to decouple the state and adjoint equations and obtain an explicit feedback control. In a mean-field game with input constraints, Hu, Huang and Li \cite{HHL2018} characterized decentralized strategies through a system of forward-backward stochastic differential equations involving a projection. For a related social optimization problem, Du and Wu \cite{DW2022} applied the stochastic maximum principle to an auxiliary control problem to construct asymptotically socially optimal strategies.

Starting from the optimality conditions for the original problem, we construct an auxiliary LQ problem with the same control constraint and without mean-field terms. We prove that the two problems have the same unique optimal control when the auxiliary parameters are chosen in terms of the expectations of the optimal state and its adjoint process. For fixed parameters satisfying the sign condition on the linear running cost, we determine a deterministic threshold $z_s$. While the optimal auxiliary state $Z_s^*$ lies above $z_s$, the control is zero and the state follows the zero-control trajectory. Once the state enters the region $Z_s^*\leq z_s$, it remains there and the optimal control is $K_s(z_s-Z_s^*)$, where $K_s$ is determined by the model coefficients and the control cone. This gives the auxiliary feedback $K_s(z_s-Z_s^*)^+$ and allows us to compute the auxiliary value function on each of the two regions.

For the original mean-field problem, the threshold $z_s$ is still coupled with the optimal state $X_s^*$. Indeed, taking expectations in the state equation introduces the term $\E[(z_s-X_s^*)^+]$, which is generally not determined by $\E[X_s^*]$ alone. To derive an equation for this term, we use the first time at which the state enters the region $X_s^*\leq z_s$. Before entry, the optimal control is zero, so the diffusion term vanishes and the state follows the zero-control trajectory determined by its initial value $\xi$. For each $s<T$, entry by time $s$ is therefore equivalent to $\xi$ lying at or below a deterministic level, and its probability is given by the distribution function of $\xi$ at that level. This yields an ordinary differential equation for the expected positive part and, together with the equations for the means and the threshold, gives a closed deterministic system. For initial states with nonnegative expectation, we prove that this system has a unique solution and use it to obtain representations of the optimal control and the value function. A dynamic programming argument then gives the feedback representation
\begin{equation*}
	u_s^*=\widehat u\bigl(s,X_s^*,\mathbb P_{X_s^*}\bigr),\qquad
	\widehat u(s,x,\nu)=K_s\bigl(\zeta(s,\nu)-x\bigr)^+.
\end{equation*}
Here $\zeta(s,\nu)$ is obtained by solving the deterministic system with initial time $s$ and initial law $\nu$. Under a cone constraint, the dependence of the optimal feedback on the current state law cannot in general be reduced to its expectation, even together with finitely many higher-order moments.

We apply our feedback representation to continuous-time mean--variance portfolio selection, for which Fischer and Livieri \cite{FL2016} studied a mean-field formulation. Under no-shorting constraints, the optimal amount invested in each stock is proportional to $(z_s-X_s^*)^+$, where $z_s$ is the terminal wealth target discounted at the risk-free rate. For deterministic initial wealth, we recover the efficient frontier of Li, Zhou and Lim \cite{LZL2002}. For random initial wealth $\xi$, the equation for the initial threshold $h$ involves the expectation $\E[(\xi-h)^+]$. Thus two initial wealth distributions with the same mean and variance can give different investment thresholds. In the unconstrained model of Fischer and Livieri \cite[Eq.~(4.8)]{FL2016}, the optimal stock holding at time $s$ is determined by current wealth $X_s^*$ and its expectation $\E[X_s^*]$.

The rest of the paper is organized as follows. Section~\ref{sec:framework} formulates the problem and states the assumptions. Section~\ref{sec:optimal} proves existence and uniqueness of the optimal control and establishes the optimality condition. Section~\ref{sec:auxiliary} constructs and solves the auxiliary problem. Section~\ref{sec:mf-solution} gives the optimal feedback control and the value function for the original mean-field problem. The final section presents the application to mean--variance portfolio selection.

\section{Problem formulation and preliminaries}\label{sec:framework}
Let $T>0$ be a fixed time horizon and $(\Omega,\mathcal F,\mathbb P)$ be a complete probability space.  Let $\{W_s,\ s\in[0,T]\}$ be a standard $d$-dimensional Brownian motion defined on $(\Omega,\mathcal F,\mathbb P)$. Let $\mathcal P_2(\mathbb R)$ denote the set of Borel probability measures $\mu$ on $\mathbb R$ such that $\int_{\mathbb R}|x|^2\,\mu(dx)<\infty$. We assume that there exists a sub-$\sigma$-field $\mathcal G_0\subset\mathcal{F}$, containing all $\mathbb{P}$-null sets of $\mathcal{F}$, such that:
\begin{itemize}[labelindent=0pt,leftmargin=*,noitemsep,topsep=2pt]
	\item $\mathcal G_0$ is independent of $W$.
	\item $\mathcal G_0$ is rich enough, that is, for every $\mu\in\mathcal P_2(\mathbb R)$, there exists $\xi\in L^2(\Omega,\mathcal G_0,\mathbb P;\mathbb R)$ with $\mathbb P_\xi=\mu$.
\end{itemize}
Here $\mathbb P_\xi$ denotes the law of $\xi$. 
We denote by $\mathbb F=(\mathcal F_s)_{0\leq s\leq T}$ the filtration generated by $W$ and augmented by $\mathcal{G}_0$.

For $0\leq a\leq b\leq T$ and a Euclidean space $E$, we use the following notation.
\begin{itemize}[labelindent=0pt,leftmargin=*,noitemsep,topsep=2pt]
	\item $L^2(\mathcal F_a;E)$ consists of $\mathcal F_a$-measurable random variables $\xi:\Omega\to E$ with
	$\|\xi\|_{L^2}\!:=\bigl(\mathbb E[|\xi|^2]\bigr)^{\frac{1}{2}}<\infty$.
	
	\item $\mathcal S^2(a,b;E)$ consists of continuous $\mathbb F$-adapted processes $Y:\Omega\times[a,b]\to E$ with
	$\|Y\|_{\mathcal S^2}:=\left(\mathbb E\left[\sup_{a\leq s\leq b}|Y_s|^2\right]\right)^{\frac{1}{2}}<\infty$.
	
	\item $\mathcal H^2(a,b;E)$ consists of $\mathbb F$-progressively measurable processes $Z:\Omega\times[a,b]\to E$ with
	$\|Z\|_{\mathcal H^2}:=\left(\mathbb E\left[\int_a^b|Z_s|^2ds\right]\right)^{\frac{1}{2}}<\infty$.
\end{itemize}

Fix $t\in[0,T]$. The state equation is the following linear mean-field stochastic differential equation
\begin{equation}\label{eq:state}
	\left\{
	\begin{aligned}
		&dX_s=(A_sX_s+\bar A_s\E[X_s]+B_s^\top u_s)ds+(D_su_s)^\top dW_s,\quad s\in[t,T],\\
		&X_t=\xi\in L^2(\mathcal F_t;\mathbb{R}).
	\end{aligned}
	\right.
\end{equation}
The cost functional is
\begin{equation}\label{eq:cost}
	\begin{aligned}
		&J(t,\xi;u)\\
		=&\frac{1}{2}\E\Bigg[
		\int_t^T\Bigl(\bar Q_s(\E[X_s])^2+2F_sX_s+u_s^\top R_su_s\Bigr)ds+GX_T^2+\bar G(\E[X_T])^2+2HX_T\Bigg].
	\end{aligned}
\end{equation}
The state $X$ is scalar and the control $u$ takes values in $\R^k$. The coefficients satisfy $A_s,\bar A_s,\bar Q_s,F_s\in\R$, $B_s\in\R^k$, $D_s\in\R^{d\times k}$, $R_s\in\mathbb S^k$ and $G,\bar G,H\in\R$. Here $\mathbb S^k$ denotes the space of real symmetric $k\times k$ matrices. For $M,N\in\mathbb S^k$, we write $M\geq N$ if $x^\top(M-N)x\geq0$ for all $x\in\R^k$.

Let $\Gamma\subset\R^k$ be a nonempty closed convex cone. Thus $\Gamma$ is closed and convex and $\alpha a\in\Gamma$ whenever $a\in\Gamma$ and $\alpha\ge0$. Its positive dual cone is
\begin{equation*}
	\Gamma^*=\{b\in\R^k:b^\top a\ge0,\ \forall a\in\Gamma\}.
\end{equation*}
A typical example is $\Gamma=\R_+^k$, for which $\Gamma^*=\R_+^k$. In portfolio selection, this constraint excludes short selling; see Hu--Zhou \cite{HZ2005}.

The admissible control set is
\begin{equation*}
	\mathcal U^\Gamma_{t,T}=\left\{u:\Omega\times[t,T]\longrightarrow\R^k: u\in \mathcal H^2(t,T;\R^k) \text{ and } u_s\in\Gamma\  dsd\mathbb{P}\text{-}a.e.\right\}.
\end{equation*}
The value function is defined by
\begin{equation*}
	V(t,\xi)=\inf_{u\in\mathcal U^\Gamma_{t,T}}J(t,\xi;u),\qquad 0\leq t\leq T,\quad \xi\in L^2(\mathcal F_t;\R).
\end{equation*}

We impose the following Assumption~(A):
\begin{enumerate}[(i),labelindent=0pt,leftmargin=*,noitemsep,topsep=2pt]
	\item $A,\bar A,\bar Q,F,B,D,R$ are deterministic bounded Borel measurable functions with the dimensions specified above and $G,\bar G,H$ are deterministic constants;
	\item There exists a constant $r_0>0$ such that $R_s\geq 0$ and $R_s+D_s^\top D_s\geq r_0 I_k$ for every $s\in[0,T]$. Moreover, $G>0$ and $G+\bar G\geq 0$.
	\item For $s\in[0,T]$, $\bar A_s\ge0$, $B_s\in\Gamma^*$;
	\item For $s\in[0,T]$, $\bar Q_s\ge0$, $F_s\ge0$ and $H\ge0$.
\end{enumerate}

Standard estimates for mean-field SDEs in \cite{BLPR2017} show that \eqref{eq:state} has a unique strong solution and that
\begin{equation*}
	\E\left[\sup_{t\le s\le T}|X_s|^2\right]\le C\left(\E\bigl[|\xi|^2\bigr]+\E\left[\int_t^T|u_s|^2\,ds\right]\right).
\end{equation*}
Moreover, let $X^i$ be the state corresponding to initial condition $\xi^i$ and control $u^i$, $i=1,2$. Then
\begin{equation}\label{eq:state-stability}
	\E\left[\sup_{t\le s\le T}|X_s^1-X_s^2|^2\right]\le C\left(\E\bigl[|\xi^1-\xi^2|^2\bigr]+\E\left[\int_t^T|u_s^1-u_s^2|^2\,ds\right]\right).
\end{equation}

The following lemma characterizes the minimizers of a differentiable convex function on a convex set by a first-order variational inequality. See \cite[Sec.~4.2.3, pp.~139--140]{BV2004} for the proof.
\begin{lemma}\label{lem:convex-optimality}
	Let $\Gamma\subset\R^k$ be a nonempty convex set and let $f:\R^k\to\R$ be a differentiable convex function. For any $x\in\Gamma$,
	\begin{equation*}
		x\in\argmin_{a\in\Gamma} f(a)
		\quad\Longleftrightarrow\quad
		\nabla f(x)^\top(a-x)\geq 0 \quad\text{for all } a\in\Gamma.
	\end{equation*}
	If $f$ is strictly convex on $\Gamma$, any $x$ satisfying this condition is the unique minimizer of $f$ on $\Gamma$.
\end{lemma}
\section{The optimality condition}\label{sec:optimal}
First, we prove that $J(t,\xi;\cdot)$ is uniformly convex on $\mathcal{H}^2(t,T;\mathbb R^k)$.
\begin{lemma}\label{lem:uc}
	Suppose that Assumption~(A) holds. There exists a constant $c_*>0$, independent of $t$ and $\xi$, such that for every $t\in[0,T]$, $\xi\in L^2(\mathcal F_t;\mathbb R)$, $u,v\in\mathcal H^2(t,T;\mathbb R^k)$ and $\theta\in[0,1]$,
	\begin{equation}\label{eq:uc}
		\begin{aligned}
			&\theta J(t,\xi;u)+(1-\theta)J(t,\xi;v)
			-J\bigl(t,\xi;\theta u+(1-\theta)v\bigr)\\
			\geq &\frac{c_*}{2}\theta(1-\theta)
			\E\left[\int_t^T|u_s-v_s|^2ds\right].
		\end{aligned}
	\end{equation}
\end{lemma}

\begin{proof}
	Fix $t\in[0,T]$ and $\xi\in L^2(\mathcal F_t;\mathbb R)$. For each control $u\in\mathcal H^2(t,T;\mathbb R^k)$, let $X^u$ denote the corresponding state process. Given two such controls $u$ and $v$, set $\omega=u-v$ and $Y=X^u-X^v$. By linearity of the state equation,
	\begin{equation*}
		X^{\theta u+(1-\theta)v}=\theta X^u+(1-\theta)X^v.
	\end{equation*}
	Therefore,
	\begin{equation}\label{eq:uc1}
		\begin{aligned}
			&\theta J(t,\xi;u)+(1-\theta)J(t,\xi;v)
			-J\bigl(t,\xi;\theta u+(1-\theta)v\bigr)\\
			=&\frac{\theta(1-\theta)}{2}\Bigg\{
			\int_t^T\bar Q_s(\E[Y_s])^2ds
			\!+\!\E\left[\int_t^T\omega_s^\top R_s\omega_sds\right]\!+\!G\operatorname{Var}(Y_T)
			\!+\!(G\!+\!\bar G)(\E[Y_T])^2\Bigg\}.
		\end{aligned}
	\end{equation}
	
	Subtracting the state equations for $X^u$ and $X^v$ and then taking expectations, we obtain
	\begin{equation}\label{eq:state-variation}
		\left\{
		\begin{aligned}
			dY_s&=\bigl(A_sY_s+\bar A_s\mathbb E[Y_s]+B_s^\top\omega_s\bigr) ds+(D_s\omega_s)^\top dW_s,\quad s\in[t,T],\quad Y_t=0,\\
			d(\mathbb E[Y_s])&=\bigl((A_s+\bar A_s)\mathbb E[Y_s]+B_s^\top\mathbb E[\omega_s]\bigr) ds\quad s\in[t,T],\quad \E[Y_t]=0.
		\end{aligned}
		\right.
	\end{equation}
	Set $h_s=\operatorname{Var}(Y_s)$. Applying It\^o's formula to $(Y_s-\mathbb E[Y_s])^2$ and taking expectations, we obtain, for almost every $s\in[t,T]$,
	\begin{equation*}
		\begin{aligned}
			\dot h_s
			&=2A_sh_s+2\mathbb E\bigl[(Y_s-\mathbb E[Y_s])B_s^\top\omega_s\bigr]
			+\mathbb E\bigl[\omega_s^\top D_s^\top D_s\omega_s\bigr]\\
			&\geq 2A_sh_s-\frac{2|B_s|^2}{r_0}h_s-\frac{r_0}{2}\mathbb E[|\omega_s|^2]
			+\mathbb E\bigl[\omega_s^\top(r_0I_k-R_s)\omega_s\bigr]\\
			&\geq -Ch_s-\mathbb E[\omega_s^\top R_s\omega_s]+\frac{r_0}{2}\mathbb E[|\omega_s|^2],
		\end{aligned}
	\end{equation*}
	where $C=2\|A\|_\infty+\frac{2\|B\|_\infty^2}{r_0}$. Here we use the inequalities
	\begin{equation*}
		2a^\top b\geq-2|a|\,|b|\geq-\varepsilon|a|^2-\frac{1}{\varepsilon}|b|^2
		\quad\text{and}\quad D_s^\top D_s\geq r_0I_k-R_s.
	\end{equation*}
	Multiplying the differential inequality by $e^{-C(T-s)}$, integrating over $[t,T]$ and using $h_t=0$, we obtain
	\begin{equation*}
		h_T+\mathbb E\left[\int_t^T e^{-C(T-s)}\omega_s^\top R_s\omega_s\,ds\right]
		\geq\frac{r_0}{2}\mathbb E\left[\int_t^T e^{-C(T-s)}|\omega_s|^2\,ds\right].
	\end{equation*}
	Since $R_s\geq0$ and $e^{-CT}\leq e^{-C(T-s)}\leq1$, it follows that
	\begin{equation}\label{eq:varience-bound}
		G\operatorname{Var}(Y_T)+\mathbb E\left[\int_t^T\omega_s^\top R_s\omega_s\,ds\right]
		\geq c_*\mathbb E\left[\int_t^T|\omega_s|^2\,ds\right],
	\end{equation}
	where $c_*=\frac{r_0}{2}\min\{1,G\}e^{-CT}>0$. Substituting this estimate into \eqref{eq:uc1} and using $\bar Q_s\geq0$ and $G+\bar G\geq0$ gives \eqref{eq:uc}.
\end{proof} 

We now use the uniform convexity condition to prove that the problem admits a unique optimal control.
\begin{proposition}\label{prop:optimal-existence}
	Fix $t\in[0,T]$ and $\xi\in L^2(\mathcal F_t;\R)$. Under Assumption~(A), there exists a unique $u^*\in\mathcal U^\Gamma_{t,T}$ such that
	\begin{equation*}
		V(t,\xi)=J(t,\xi;u^*)=\inf_{u\in\mathcal U^\Gamma_{t,T}}J(t,\xi;u).
	\end{equation*}
\end{proposition}

\begin{proof}
	Write $\mathcal H=\mathcal H^2(t,T;\R^k)$.
	Applying the argument in \cite[proof of Proposition~3.1(ii)]{S2017}
	to \eqref{eq:uc} gives $V(t,\xi)>-\infty$.
	Since $0$ is admissible, $V(t,\xi)\leq J(t,\xi;0)<\infty$.
	Let $(u^n)_{n\geq1}$ be a minimizing sequence in $\mathcal U^\Gamma_{t,T}$
	such that $J(t,\xi;u^n)\downarrow V(t,\xi)$.
	By \eqref{eq:uc}, for any $m,n$,
	\begin{equation*}
	\frac{1}{2}\bigl(J(t,\xi;u^m)+J(t,\xi;u^n)\bigr)-J\left(t,\xi;\frac{u^m+u^n}{2}\right)\geq \frac{1}{8}c_*\|u^m-u^n\|_{\mathcal H}^2.
	\end{equation*}	
	Since $\mathcal U^\Gamma_{t,T}$ is convex, $\frac{u^m+u^n}{2}\in\mathcal U^\Gamma_{t,T}$. Hence
	\begin{equation*}
		\frac{c_*}{8}\|u^m-u^n\|_{\mathcal H}^2
		\le\frac{1}{2}\bigl(J(t,\xi;u^m)+J(t,\xi;u^n)\bigr)-V(t,\xi)\longrightarrow0,\quad m,n\rightarrow\infty.
	\end{equation*}
	Therefore $\{u^n\}_{n\geq 1}\subset\mathcal U^\Gamma_{t,T}$ is a Cauchy sequence in $\mathcal{H}^2(t,T;\R^k)$ and $u^n\to u^*$ for some $u^*\in\mathcal H$. Closedness of $\Gamma$ gives $u^*\in\mathcal U^\Gamma_{t,T}$. By \eqref{eq:state-stability}, $X^{u^n}\to X^{u^*}$ in $\mathcal S^2(t,T;\R)$. Consequently, $J(t,\xi;u^n)\to J(t,\xi;u^*)=V(t,\xi)$, so $u^*$ is the optimal control.
	
	For uniqueness, if $u$ and $v$ are both optimal, then by \eqref{eq:uc}
	\begin{equation*}
		\begin{aligned}
			\frac{c_*}{2}\theta(1-\theta)\mathbb E\left[\int_t^T|u_s-v_s|^2ds\right]\leq V(t,\xi)-J(t,\xi;\theta u+(1-\theta) v)\leq 0.
		\end{aligned}
	\end{equation*}
	Hence $u=v,\ dsd\mathbb{P}\text{-}a.e.$
\end{proof}

Next, we give the necessary and sufficient optimality conditions.
For $u\in\mathcal U^\Gamma_{t,T}$, let $(p^u,q^u)$ solve the adjoint equation
\begin{equation}\label{eq:adjoint}
	\begin{cases}
		dp_s^u=-\bigl(A_sp_s^u+\bar A_s\E[p_s^u]+\bar Q_s\E[X_s^u]+F_s\bigr)ds+(q_s^u)^\top dW_s,\quad s\in[t,T],\\
		p_T^u=GX_T^u+\bar G\E[X_T^u]+H.
	\end{cases}
\end{equation}
This mean-field BSDE has a unique solution $(p^u,q^u)$ in $\mathcal S^2(t,T;\R)\times\mathcal H^2(t,T;\R^d)$.

\begin{proposition}\label{prop:smp}
	Suppose that Assumption~(A) holds. If $u^*\in\mathcal U^\Gamma_{t,T}$ is an optimal control, then for every $a\in\Gamma$,
	\begin{equation}\label{eq:vi}
		\bigl(R_su_s^*+B_sp_s^*+D_s^\top q_s^*\bigr)^\top(a-u_s^*)\ge0,\qquad dsd\mathbb P\text{-a.e.},
	\end{equation}
	where $(p^*,q^*):=(p^{u^*},q^{u^*})$. Conversely, if $\bar u\in\mathcal U^\Gamma_{t,T}$ and its state and adjoint processes satisfy \eqref{eq:adjoint} and \eqref{eq:vi}, then $\bar u$ is the unique optimal control.
\end{proposition}

\begin{proof}
	Let $u,v\in\mathcal U^\Gamma_{t,T}$ and set $\delta u=v-u$. By convexity, $u^\varepsilon=u+\varepsilon\delta u\in\mathcal U^\Gamma_{t,T}$, where $\varepsilon\in[0,1]$. Let $Y$ be the unique solution of
	\begin{equation*}
		\begin{cases}
			dY_s=(A_sY_s+\bar A_s\E[Y_s]+B_s^\top\delta u_s)\,ds+(D_s\delta u_s)^\top dW_s,\\
			Y_t=0.
		\end{cases}
	\end{equation*}
	Since $X^{u^\varepsilon}=X^u+\varepsilon Y$, we have
	\begin{equation}\label{eq:variation-expansion}
		\begin{aligned}
			&J(t,\xi;u^\varepsilon)-J(t,\xi;u)\\
			=&\varepsilon\Bigg\{
			\E\left[\int_t^T u_s^\top R_s\delta u_sds\right]
			\!+\!\int_t^T(\bar Q_s\E[X_s^u]+F_s)\E[Y_s]ds
			\!+\!\E\bigl[(GX_T^u\!+\!\bar G\E[X_T^u]\!+\!H)Y_T\bigr]\Bigg\}\\
			&+\frac{\varepsilon^2}{2}\Bigg\{
			\E\left[\int_t^T\delta u_s^\top R_s\delta u_sds\right]
			+\int_t^T\bar Q_s(\E[Y_s])^2ds
			+G\E[Y_T^2]+\bar G(\E[Y_T])^2\Bigg\}.
		\end{aligned}
	\end{equation}
	Applying It\^o's formula to $p_s^uY_s$ and integrating over $[t,T]$, we obtain
	\begin{equation*}
		\begin{aligned}
			p_T^uY_T=&\int_t^T\Bigl[\bar A_s\bigl(p_s^u\E[Y_s]-Y_s\E[p_s^u]\bigr)-\bigl(\bar Q_s\E[X_s^u]+F_s\bigr)Y_s+(B_sp_s^u+D_s^\top q_s^u)^\top\delta u_s\Bigr]ds\\
			&+\int_t^T\bigl(p_s^uD_s\delta u_s+Y_sq_s^u\bigr)^\top dW_s.
		\end{aligned}
	\end{equation*}
	Since $\E[p_s^u\E[Y_s]]=\E[p_s^u]\E[Y_s]=\E[Y_s\E[p_s^u]]$, we have
	\begin{equation}\label{eq:duality}
		\E[p_T^uY_T]+\int_t^T\bigl(\bar Q_s\E[X_s^u]+F_s\bigr)\E[Y_s]\,ds=\E\left[\int_t^T(B_sp_s^u+D_s^\top q_s^u)^\top\delta u_s\,ds\right].
	\end{equation}
	Using the terminal condition, we obtain 
	\begin{equation*}
	\lim_{\varepsilon\downarrow0}\frac{J(t,\xi;u+\varepsilon\delta u)-J(t,\xi;u)}{\varepsilon}=\E\left[\int_t^T(R_su_s+B_sp_s^u+D_s^\top q_s^u)^\top\delta u_s\,ds\right].
	\end{equation*}
	If $u=u^*$ is optimal, set $g=Ru^*+Bp^*+D^\top q^*\in\mathcal{H}^2(t,T;\R^k)$. Then
	\begin{equation*}
		\E\left[\int_t^T g_s^\top(v_s-u_s^*)ds\right]\geq0,\qquad v\in\mathcal U^\Gamma_{t,T}.
	\end{equation*}
	Set $h_s=\operatorname{Proj}_{\Gamma}(-g_s)\in\Gamma$, where $\operatorname{Proj}_{\Gamma}(y):=\operatorname*{argmin}_{a\in\Gamma}|y-a|^2$.
	By Lemma~\ref{lem:convex-optimality}, the projection $h_s$ satisfies
	\begin{equation*}
		2(g_s+h_s)^\top(a-h_s)\geq 0
		\qquad \text{for every } a\in\Gamma.
	\end{equation*}
	Taking $a=0$ and $a=2h_s$ gives $g_s^\top h_s=-|h_s|^2$ and hence $|h_s|\leq |g_s|$. Thus $h$ is square integrable and takes values in $\Gamma$.
	Since $\Gamma$ is closed under addition,
	$v=u^*+h\in\mathcal U^\Gamma_{t,T}$, hence
	\begin{equation*}
		0\le\E\left[\int_t^Tg_s^\top h_s\,ds\right]=-\E\left[\int_t^T|h_s|^2\,ds\right].
	\end{equation*}
	Thus $h_s=0$ and $g_s\in\Gamma^*$ almost everywhere.
	Taking $v=0$ gives $\E[\int_t^T g_s^\top u_s^*ds]\leq0$.
	Since $g_s^\top u_s^*\geq0$ almost everywhere, we obtain
	$g_s^\top u_s^*=0$ almost everywhere. Hence, for every $a\in\Gamma$,
	\begin{equation*}
		\bigl(R_su_s^*+B_sp_s^*+D_s^\top q_s^*\bigr)^\top(a-u_s^*)=\bigl(R_su_s^*+B_sp_s^*+D_s^\top q_s^*\bigr)^\top a\geq0,\qquad dsd\mathbb P\text{-a.e.}
	\end{equation*}
	
	We next prove sufficiency. Suppose that $\bar u$ satisfies the conditions of the proposition. For any $v\in\mathcal U^\Gamma_{t,T}$, set $\delta u=v-\bar u$ and $Y=X^v-X^{\bar u}$. Taking $\varepsilon=1$ in \eqref{eq:variation-expansion} and using \eqref{eq:duality} and \eqref{eq:uc}, we obtain
	\begin{equation*}
		\begin{aligned}
			&J(t,\xi;v)-J(t,\xi;\bar u)\\
			=&\E\left[\int_t^T(R_s\bar u_s+B_s\bar p_s+D_s^\top\bar q_s)^\top\delta u_sds\right]+\frac{1}{2}\E\left[\int_t^T\delta u_s^\top R_s\delta u_sds\right]\\
			&+\frac{1}{2}\int_t^T\bar Q_s\bigl(\E[Y_s]\bigr)^2ds+\frac{G}{2}\operatorname{Var}(Y_T)+\frac{G+\bar G}{2}\bigl(\E[Y_T]\bigr)^2\\
			&\geq\frac{c_*}{2}\E\left[\int_t^T|\delta u_s|^2ds\right]\geq 0.
		\end{aligned}
	\end{equation*}
	Therefore $\bar u$ is optimal.
\end{proof}

\section{An auxiliary problem without mean-field terms}\label{sec:auxiliary}
\subsection{Construction of the auxiliary problem}

For fixed $t\in[0,T]$ and $\xi\in L^2(\mathcal{F}_t;\R)$, let $m,\lambda:[t,T]\to\R$ be bounded Borel functions and $\gamma\in\R$. Consider the state equation without mean-field terms
\begin{equation}\label{eq:aux-state}
	\begin{cases}
		dZ_s^{m,u}=(A_sZ_s^{m,u}+\bar A_sm_s+B_s^\top u_s)\,ds+(D_su_s)^\top dW_s,\quad s\in[t,T],\\
		Z_t^{m,u}=\xi.
	\end{cases}
\end{equation}
The cost and value functions are
\begin{equation}\label{eq:aux-cost}
	\begin{aligned}
		\mathcal J^{m,\lambda,\gamma}(t,\xi;u)&=\E\left[\int_t^T\left(\frac{1}{2}u_s^\top R_su_s+\lambda_sZ_s^{m,u}\right)ds+\frac{G}{2}(Z_T^{m,u})^2+\gamma Z_T^{m,u}\right],\\
		\mathcal V^{m,\lambda,\gamma}(t,\xi)&=\inf_{u\in\mathcal U^\Gamma_{t,T}}\mathcal J^{m,\lambda,\gamma}(t,\xi;u).
	\end{aligned}
\end{equation}

\begin{lemma}\label{lem:aux-optimality}
	Suppose that Assumption~(A) holds. For any deterministic data $(m,\lambda,\gamma)$ satisfying the conditions above, the auxiliary problem admits a unique optimal control, denoted by $u^{*,m,\lambda,\gamma}$.
	
	For $u\in\mathcal U^\Gamma_{t,T}$, let $Z^{m,u}$ be the corresponding state and let $(p^{m,\lambda,\gamma,u},q^{m,\lambda,\gamma,u})$ be the solution of the adjoint equation
	\begin{equation}\label{eq:aux-adjoint}
		\begin{cases}
			dp_s^{m,\lambda,\gamma,u}=-(A_sp_s^{m,\lambda,\gamma,u}+\lambda_s)\,ds+(q_s^{m,\lambda,\gamma,u})^\top dW_s,\\
			p_T^{m,\lambda,\gamma,u}=GZ_T^{m,u}+\gamma.
		\end{cases}
	\end{equation}
	Then $u$ is optimal for the auxiliary problem if and only if for all $a\in\Gamma$
	\begin{equation}\label{eq:aux-smp}
		(R_su_s+B_sp_s^{m,\lambda,\gamma,u}+D_s^\top q_s^{m,\lambda,\gamma,u})^\top(a-u_s)\geq 0,\quad dsd\mathbb P\text{-a.e.}
	\end{equation}
	
	Moreover, let $u^*$ be the unique optimal control for the original mean-field problem, with corresponding state $X^*$ and adjoint processes $(p^*,q^*)$. Set
	\begin{equation}\label{eq:fixed-data}
		m_s=\E[X_s^*],\quad\lambda_s=\bar A_s \E[p_s^*]+\bar Q_s \E[X_s^*]+F_s,\quad \gamma=\bar G\E[X_T^*]+H.
	\end{equation}
	Then 
	\begin{equation*}
		u^{*,m,\lambda,\gamma}=u^*,\qquad Z^{m,u^*}=X^*,\qquad p^{m,\lambda,\gamma,u^*}=p^*,\qquad q^{m,\lambda,\gamma,u^*}=q^*.
	\end{equation*}
\end{lemma}

\begin{proof}
	First, fix $(m,\lambda,\gamma)$ and write $\mathcal J(u)=\mathcal J^{m,\lambda,\gamma}(t,\xi;u)$. For any $u,v\in\mathcal U^\Gamma_{t,T}$, set $\delta u=v-u$ and $Y=Z^{m,v}-Z^{m,u}$. Subtracting the two state equations gives
	\begin{equation*}
		dY_s=(A_sY_s+B_s^\top\delta u_s)\,ds+(D_s\delta u_s)^\top dW_s,\qquad Y_t=0.
	\end{equation*}
	This is \eqref{eq:state-variation} with $\bar A=0$. Applying \eqref{eq:varience-bound} and using $\E[Y_T^2]\geq\operatorname{Var}(Y_T)$, we obtain
	\begin{equation}\label{eq:aux-Y}
		\E\left[\int_t^T\delta u_s^\top R_s\delta u_s\,ds+GY_T^2\right]
		\geq c_*\E\left[\int_t^T|\delta u_s|^2\,ds\right].
	\end{equation}
	For any $\theta\in[0,1]$, set $u^\theta=(1-\theta)u+\theta v$. Then $Z^{m,u^\theta}=Z^{m,u}+\theta Y$, so by \eqref{eq:aux-Y} we have
	\begin{equation*}
		\begin{aligned}
			(1-\theta)\mathcal J(u)+\theta\mathcal J(v)-\mathcal J(u^\theta)=&\frac{\theta(1-\theta)}{2}\E\left[\int_t^T\delta u_s^\top R_s\delta u_sds+GY_T^2\right]\\
			\geq&\frac{c_*\theta(1-\theta)}{2}\E\left[\int_t^T|\delta u_s|^2ds\right].
		\end{aligned}
	\end{equation*}
	Thus the auxiliary cost functional also satisfies the uniform convexity condition \eqref{eq:uc}. The same minimizing sequence argument as in the proof of Proposition \ref{prop:optimal-existence} shows that the auxiliary problem admits a unique optimal control.
	
	Next, applying It\^o's formula to $p_s^{m,\lambda,\gamma,u}Y_s$, integrating over $[t,T]$ and taking expectations, we obtain
	\begin{equation*}
		\begin{aligned}
			D\mathcal J(u)[\delta u]
			&=\E\left[\int_t^T\bigl(\lambda_sY_s+u_s^\top R_s\delta u_s\bigr)\,ds+(GZ_T^{m,u}+\gamma)Y_T\right]\\
			&=\E\left[\int_t^T\bigl(R_su_s+B_sp_s^{m,\lambda,\gamma,u}+D_s^\top q_s^{m,\lambda,\gamma,u}\bigr)^\top\delta u_s\,ds\right].
		\end{aligned}
	\end{equation*}
	By convexity and the projection argument in Section~\ref{sec:optimal}, $u$ is optimal if and only if \eqref{eq:aux-smp} holds.
	
	Finally, let $u^*$ be the unique optimal control for the original mean-field problem, with state $X^*$ and adjoint processes $(p^*,q^*)$. Choose $(m,\lambda,\gamma)$ as in \eqref{eq:fixed-data}. For these data, the auxiliary state under $u^*$ satisfies
	\begin{equation*}
		dZ_s^{m,u^*}=\bigl(A_sZ_s^{m,u^*}+\bar A_s\E[X_s^*]+B_s^\top u_s^*\bigr)\,ds+(D_su_s^*)^\top dW_s,\qquad Z_t^{m,u^*}=\xi.
	\end{equation*}
	By \eqref{eq:state}, $X^*$ satisfies the same equation with the same initial condition. Thus $Z^{m,u^*}=X^*$ by uniqueness. The auxiliary adjoint equation therefore becomes
	\begin{equation*}
		\begin{cases}
			dp_s^{m,\lambda,\gamma,u^*}
			=-\bigl(A_sp_s^{m,\lambda,\gamma,u^*}+\bar A_s\E[p_s^*]+\bar Q_s\E[X_s^*]+F_s\bigr)ds+(q_s^{m,\lambda,\gamma,u^*})^\top dW_s,\\
			p_T^{m,\lambda,\gamma,u^*}=GZ_T^{m,u^*}+\bar G\E[X_T^*]+H=GX_T^*+\bar G\E[X_T^*]+H.
		\end{cases}
	\end{equation*}
	The pair $(p^*,q^*)$ also solves this linear BSDE. By uniqueness,
	\begin{equation*}
		p^{m,\lambda,\gamma,u^*}=p^*,\qquad q^{m,\lambda,\gamma,u^*}=q^*.
	\end{equation*}
	
	Since $u^*$ is optimal for the original problem, it satisfies \eqref{eq:vi}. Hence, for all $a\in\Gamma$,
	\begin{equation*}
		\begin{aligned}
			&\bigl(R_su_s^*+B_sp_s^{m,\lambda,\gamma,u^*}+D_s^\top q_s^{m,\lambda,\gamma,u^*}\bigr)^\top(a-u_s^*)\\
			=&\bigl(R_su_s^*+B_sp_s^*+D_s^\top q_s^*\bigr)^\top(a-u_s^*)\geq0.
		\end{aligned}
	\end{equation*}
	Thus $u^*$ satisfies \eqref{eq:aux-smp}, and uniqueness of the optimal control for the auxiliary problem gives $u^{*,m,\lambda,\gamma}=u^*$.
\end{proof}

\subsection{Solution of the auxiliary problem}
In this subsection, we derive the optimal feedback for fixed data $(m,\lambda,\gamma)$ satisfying $\lambda_s\geq0$ for almost every $s\in[t,T]$. By Lemma \ref{lem:aux-optimality}, once we have found its optimal control $u^{*,m,\lambda,\gamma}$, we get the optimal control for the original mean-field problem by choosing $(m,\lambda,\gamma)$ as in \eqref{eq:fixed-data}.
For simplicity, we write $u^*$ for the optimal control of the auxiliary problem, $Z^*$ for its state and $(p^*,q^*)$ for its adjoint processes. 

We show below that the unique optimal control of the auxiliary problem has the feedback form
\begin{equation*}
	u_s^*=K_s(z_s-Z_s^*)^+,
\end{equation*}
where the deterministic functions $K,P,z$ are given by 
\begin{equation}\label{eq:KPz}
	\left\{
	\begin{aligned}
		&K_s=\argmin_{a\in\Gamma}\left\{\frac{1}{2}a^\top(R_s+P_sD_s^\top D_s)a-P_sB_s^\top a\right\},\\
		&\dot P_s+2A_sP_s-P_sB_s^\top K_s=0, \qquad P_T=G,\\
		&\dot z_s=A_sz_s+\bar A_sm_s+\frac{\lambda_s}{P_s}, \qquad z_T=-\frac{\gamma}{G}.
	\end{aligned}
	\right.
\end{equation}

\begin{lemma}\label{lem:KPz}
	Suppose that Assumption~(A) holds. \eqref{eq:KPz} admits a unique deterministic solution $(K,P,z)$ on $[t,T]$. The function $K:[t,T]\to\Gamma$ is bounded and Borel measurable and $P$ and $z$ are absolutely continuous. Moreover, there exist constants $0<\underline P\leq\overline P<\infty$, independent of $(m,\lambda,\gamma)$, such that
	\begin{equation*}
		\underline P\leq P_s\leq\overline P,\qquad s\in[t,T].
	\end{equation*}
\end{lemma}

\begin{proof}
	For $s\in[t,T]$ and $\rho>0$, let
	\begin{equation*}
		\kappa_s(\rho)=\argmin_{a\in\Gamma}\left\{\frac{1}{2}a^\top(R_s+\rho D_s^\top D_s)a-\rho B_s^\top a\right\}.
	\end{equation*}
	By Assumption (A.ii), $R_s+\rho D_s^\top D_s\geq r_0\min\{1,\rho\}I_k$. Since $\Gamma$ is closed and convex, $\kappa_s(\rho)$ exists and is unique. The objective is Borel measurable in $(s,\rho)$ and continuous in $a$,
	so its unique minimizer $\kappa_s(\rho)$ is jointly Borel measurable in $(s,\rho)$. We now show that $\rho\mapsto\kappa_s(\rho)$ is locally Lipschitz on $(0,\infty)$, uniformly in $s\in[t,T]$.
	
	By Lemma~\ref{lem:convex-optimality}, $\kappa_s(\rho)$ satisfies
	\begin{equation}\label{eq:kappa-vi}
		\bigl((R_s+\rho D_s^\top D_s)\kappa_s(\rho)-\rho B_s\bigr)^\top\bigl(a-\kappa_s(\rho)\bigr)\geq 0,\qquad a\in\Gamma.
	\end{equation}
	Since $\Gamma$ is a cone, taking $a=0$ in \eqref{eq:kappa-vi} and using Assumption (A.ii), we have
	\begin{equation*}
	\begin{aligned}
		r_0\min\{1,\rho\}|\kappa_s(\rho)|^2\leq\kappa_s(\rho)^\top(R_s+\rho D_s^\top D_s)\kappa_s(\rho)\leq\rho B_s^\top\kappa_s(\rho)\leq\rho \|B\|_\infty|\kappa_s(\rho)|.
	\end{aligned}
    \end{equation*}	
	Hence, for every $\rho>0$,
	\begin{equation*}
		B_s^\top\kappa_s(\rho)\geq 0,\qquad |\kappa_s(\rho)|\leq\frac{\|B\|_\infty}{r_0}(1+\rho).
	\end{equation*}
	
	Fix $0<\delta<L$ and let $\rho_1,\rho_2\in[\delta,L]$. In \eqref{eq:kappa-vi}, take $a=\kappa_s(\rho_2)$ for $\rho=\rho_1$ and $a=\kappa_s(\rho_1)$ for $\rho=\rho_2$. Adding the two inequalities, we obtain
	\begin{equation*}
		\begin{aligned}
			r_0\min\{1,\delta\}|\kappa_s(\rho_1)-\kappa_s(\rho_2)|^2
			&\leq(\kappa_s(\rho_1)-\kappa_s(\rho_2))^\top(R_s+\rho_1D_s^\top D_s)(\kappa_s(\rho_1)-\kappa_s(\rho_2))\\
			&\leq(\rho_1-\rho_2)(B_s-D_s^\top D_s\kappa_s(\rho_2))^\top(\kappa_s(\rho_1)-\kappa_s(\rho_2))\\
			&\leq C_L|\rho_1-\rho_2||\kappa_s(\rho_1)-\kappa_s(\rho_2)|.
		\end{aligned}
	\end{equation*}
	Thus, there exists a constant $C_{\delta,L}$ independent of $s$ such that
	\begin{equation*}
		|\kappa_s(\rho_1)-\kappa_s(\rho_2)|\leq C_{\delta,L}|\rho_1-\rho_2|,\qquad s\in[t,T].
	\end{equation*}

	The function $f(s,\rho):=\rho(B_s^\top\kappa_s(\rho)-2A_s)$ is Borel measurable. For each compact set in $(0,+\infty)$, uniformly in $s$, $f$ is bounded and uniformly Lipschitz in $\rho$ and the equation for $P$ can be written as
	\begin{equation*}
		\dot P_s=f(s,P_s),\quad s\in[t,T],\qquad P_T=G.
	\end{equation*}
	By \cite[Chapter I, Theorem 5.3]{H1980} and $G>0$, there exists a unique positive solution $P$ on $[T-\varepsilon,T]$ for some $\varepsilon>0$.
	
	On its maximal interval of positivity in $[t,T]$, the solution satisfies
	\begin{equation*}
		P_s=G\exp\left(\int_s^T\bigl(2A_r-B_r^\top\kappa_r(P_r)\bigr)\,dr\right)\leq G e^{2\|A\|_\infty(T-t)}=:\overline P,
	\end{equation*}
	since $B_r^\top\kappa_r(P_r)\geq 0$. The uniform bound on $\kappa_r(\rho)$ for $0<\rho\leq\overline P$ then gives $P_s\geq\underline P>0$. Since $P_s$ remains in the compact interval $[\underline P,\overline P]\subset(0,\infty)$, it follows from \cite[Chapter~I, Theorem 5.2]{H1980} that $P$ extends to all of $[t,T]$.
	
	Finally, set $K_s=\kappa_s(P_s)$. The bound on $\kappa_s(P_s)$ gives the boundedness of $K$. Since $P_s\geq\underline P>0$, the linear terminal value problem for $z$ in \eqref{eq:KPz} admits a unique absolutely continuous solution on $[t,T]$.
\end{proof}

By Lemma~\ref{lem:KPz}, $K$ and $z$ are deterministic and bounded.
Hence the feedback map $x\mapsto K_s(z_s-x)^+$ is Lipschitz continuous
in $x$ and has linear growth, uniformly in $s$. Thus the closed-loop state equation \eqref{eq:aux-state} has a unique solution $Z^*\in\mathcal{S}^2(t,T;\R)$ and the adjoint equation \eqref{eq:aux-adjoint} then admits a unique pair $(p^*,q^*)\in\mathcal{S}^2(t,T;\R)\times\mathcal{H}^2(t,T;\R^d)$. Since $K_s\in\Gamma$ and $Z^*\in\mathcal{S}^2(t,T;\R)$, $u^*$ is $\Gamma$-valued and square integrable, hence $u^*\in\mathcal{U}^\Gamma_{t,T}$.

\begin{lemma}\label{lem:invariance}
	Suppose that Assumption~(A) holds and $\lambda\geq 0$. For every stopping time $\sigma$ taking values in $[t,T]$, almost surely on the event $\{z_\sigma\ge Z_\sigma^*\}$,
	\begin{equation*}
		z_s\ge Z_s^*,\qquad s\in[\sigma,T].
	\end{equation*}
\end{lemma}

\begin{proof}
	Set $Y_s=Z_s^*-z_s$. By \eqref{eq:aux-state}, \eqref{eq:KPz} and the definition of $u^*$, we obtain
	\begin{equation}\label{eq:Y}
		\begin{aligned}
			dY_s
			&=\bigl(A_sZ_s^*+\bar A_sm_s+B_s^\top K_s(z_s-Z_s^*)^+\bigr)ds\\
			&\quad{}+(z_s-Z_s^*)^+(D_sK_s)^\top dW_s
			-\left(A_sz_s+\bar A_sm_s+\frac{\lambda_s}{P_s}\right)ds\\
			&=\left(A_sY_s+B_s^\top K_sY_s^--\frac{\lambda_s}{P_s}\right)ds
			+Y_s^-(D_sK_s)^\top dW_s.
		\end{aligned}
	\end{equation}
	For a stopping time $\sigma\in[t,T]$, consider the linear SDE
	\begin{equation*}
		d\widehat Y_s=\left[(A_s-B_s^\top K_s)\widehat Y_s-\frac{\lambda_s}{P_s}\right]ds-\widehat Y_s(D_sK_s)^\top dW_s,\qquad \widehat Y_\sigma=Y_\sigma.
	\end{equation*}
	Define
	\begin{equation*}
		\Psi_{\sigma,s}=\exp\left\{\int_\sigma^s\left(A_a-B_a^\top K_a-\frac{1}{2}|D_aK_a|^2\right)da-\int_\sigma^s(D_aK_a)^\top dW_a\right\}>0.
	\end{equation*}
	Then
	\begin{equation*}
		\widehat Y_s=\Psi_{\sigma,s}\left[Y_\sigma-\int_\sigma^s\Psi_{\sigma,a}^{-1}\frac{\lambda_a}{P_a}\,da\right],\qquad s\in[\sigma,T].
	\end{equation*}
	On $\{z_\sigma\ge Z_\sigma^*\}$, we have $Y_\sigma\le0$. Since $\lambda\ge0$ and $P>0$, it follows that $\widehat Y_s\le0$ and hence $\widehat Y_s^-=-\widehat Y_s$. On this event, $\widehat Y$ also solves \eqref{eq:Y}. So the uniqueness of SDE gives $\widehat Y=Y$ and therefore $z_s\ge Z_s^*$ on $\{z_\sigma\ge Z_\sigma^*\}$ for all $s\in[\sigma,T]$.
\end{proof}

For $x\in\R$, let $Z^0$ denote the zero-control state given by
\begin{equation}\label{eq:zero-control}
	dZ_s^0=(A_sZ_s^0+\bar A_sm_s)ds,\qquad Z_t^0=x\in \R.
\end{equation}
Then
\begin{equation}\label{eq:zero-gap}
	z_s-Z_s^0=\Phi_{t,s}(z_t-x+\eta_s),\qquad
	\eta_s:=\int_t^s\Phi_{t,a}^{-1}\frac{\lambda_a}{P_a}da,\qquad
	\Phi_{r,s}:=\exp\!\left(\int_r^s A_a\,da\right).
\end{equation}
When $\lambda\geq 0$, the function $\eta$ is continuous and nondecreasing. We define the following deterministic time 
\begin{equation}\label{eq:tau}
	\tau=\tau(t,x):=\inf\{s\in[t,T]:z_s\geq Z_s^0\}\wedge T
	=\inf\{s\in[t,T]:z_t+\eta_s\geq x\}\wedge T,
\end{equation}
where $\inf\varnothing=\infty$. We also define the deterministic function
\begin{equation*}
	c_s:=-\frac{\gamma^2}{2G}+\int_s^T\lambda_a z_a\,da,\qquad s\in[t,T].
\end{equation*}

\begin{theorem}\label{thm:aux-optimal}
	Suppose that Assumption~(A) holds and $\lambda\geq 0$. Let $(K,P,z)$ be given by \eqref{eq:KPz}. For the initial condition $(t,x)\in[0,T]\times\R$, the unique optimal control of the auxiliary problem is
	\begin{equation}\label{eq:aux-feedback}
		u_s^*=K_s(z_s-Z_s^*)^+,\quad s\in[t,T],\quad dsd\mathbb{P}\text{-}a.e.,
	\end{equation}
	where $Z^*$ is the corresponding closed-loop state with $Z_t^*=x$. The value function is 
	\begin{equation*}
		\mathcal V(t,x)=w(t,x):=\int_t^\tau\lambda_sZ_s^0\,ds
		+\frac{1}{2}P_\tau(Z_\tau^0-z_\tau)^2+c_\tau.
	\end{equation*}
	
	Moreover, for every $\xi\in L^2(\Omega,\mathcal F_t,\mathbb P;\R)$, the unique optimal control $u^*$ is still given by \eqref{eq:aux-feedback}, where $Z^*$ is the closed-loop state with $Z_t^*=\xi$ and
	\begin{equation*}
		\mathcal V(t,\xi)
		=\E\!\left[w(t,\xi)\right].
	\end{equation*}
\end{theorem}
\begin{proof}
The case $t=T$ follows immediately from the terminal conditions, so we assume that $t<T$. First consider the case $t<\tau<T$. By the definition of $\tau$, we have $z_s<Z_s^0$ for $t\leq s<\tau$, so $(z_s-Z_s^0)^+=0$. Thus $Z^0$ satisfies the closed-loop state equation on $[t,\tau)$,
\begin{equation*}
	dZ_s^0=\bigl(A_sZ_s^0+\bar A_sm_s+B_s^\top K_s(z_s-Z_s^0)^+\bigr)\,ds+(z_s-Z_s^0)^+(D_sK_s)^\top dW_s.
\end{equation*}
Since $Z_t^0=Z_t^*=x$, uniqueness and continuity give $Z_\tau^*=Z_\tau^0=z_\tau$. Lemma~\ref{lem:invariance} gives $z_s\geq Z_s^*$ for all $s\in[\tau,T]$. Hence
\begin{equation*}
	u_s^*=
	\begin{cases}
		0, & t\leq s\leq\tau,\\
		K_s(z_s-Z_s^*), & \tau<s\leq T.
	\end{cases}
\end{equation*}
On $[\tau,T]$, set
\begin{equation}\label{eq:aux-first}
	p_s=P_s(Z_s^*-z_s),\qquad q_s=P_s(z_s-Z_s^*)D_sK_s.
\end{equation}
Applying It\^o's formula to $P_s(Z_s^*-z_s)$ and using the equations for $P$ and $z$ in \eqref{eq:KPz}, we obtain
\begin{equation*}
	\begin{aligned}
		dp_s
		&=\dot P_s(Z_s^*-z_s)\,ds
		+P_s\bigl(A_sZ_s^*+\bar A_sm_s+B_s^\top u_s^*\bigr)\,ds-P_s\dot z_sds
		+P_s(D_su_s^*)^\top dW_s\\
		&=\bigl[(\dot P_s+A_sP_s-P_sB_s^\top K_s)(Z_s^*-z_s)-\lambda_s\bigr]ds
		+P_s(z_s-Z_s^*)(D_sK_s)^\top dW_s\\
		&=-(A_sp_s+\lambda_s)\,ds+q_s^\top dW_s.
	\end{aligned}
\end{equation*}
Moreover, $p_T=P_T(Z_T^*-z_T)=GZ_T^*+\gamma$. Thus $(p,q)$ satisfies the adjoint equation on $[\tau,T]$.

Since $Z_\tau^*=z_\tau$, we have $p_\tau=0$. On $[t,\tau]$, set
\begin{equation*}
	p_s=\int_s^\tau\Phi_{s,a}\lambda_a\,da,\qquad q_s=0.
\end{equation*}
Using $\partial_s\Phi_{s,a}=-A_s\Phi_{s,a}$, we obtain
\begin{equation*}
	dp_s=-\left(\lambda_s+A_s\int_s^\tau\Phi_{s,a}\lambda_a\,da\right)ds
	=-(A_sp_s+\lambda_s)\,ds.
\end{equation*}
Thus $(p,q)$ also satisfies the adjoint equation on $[t,\tau]$ and $p$ is continuous on $[t,T]$. By uniqueness of the adjoint equation, $(p,q)=(p^*,q^*)$ on $[t,T]$.

We next verify the optimality condition \eqref{eq:aux-smp}. Since $q_s^*=P_sD_su_s^*$ on both intervals,
\begin{equation*}
	R_su_s^*+B_sp_s^*+D_s^\top q_s^*=(R_s+P_sD_s^\top D_s)u_s^*+B_sp_s^*.
\end{equation*}
By Lemma~\ref{lem:convex-optimality} and $R_s+P_sD_s^\top D_s>0$, \eqref{eq:aux-smp} is equivalent to
\begin{equation}\label{eq:aux-ver}
	u_s^*=\argmin_{a\in\Gamma}\left\{\frac{1}{2}a^\top(R_s+P_sD_s^\top D_s)a+p_s^*B_s^\top a\right\}.
\end{equation}

For $t\leq s\leq\tau$, we have $p_s^*\geq0$ since $\Phi_{s,a}>0$ and $\lambda_a\geq0$. As $B_s\in\Gamma^*$, it follows that $p_s^*B_s^\top a\geq0$ for every $a\in\Gamma$. Hence the minimum is attained at $a=0=u_s^*$.

For $\tau<s\leq T$, we have $p_s^*=-P_s(z_s-Z_s^*)$. If $z_s>Z_s^*$, write $a=(z_s-Z_s^*)b$. Since $\Gamma$ is a cone and $z_s-Z_s^*>0$, we have
\begin{equation*}
	\begin{aligned}
		&\min_{a\in\Gamma}
		\left\{\frac{1}{2}a^\top(R_s+P_sD_s^\top D_s)a+p_s^*B_s^\top a\right\}\\
		=&(z_s-Z_s^*)^2\min_{b\in\Gamma}
		\left\{\frac{1}{2}b^\top(R_s+P_sD_s^\top D_s)b-P_sB_s^\top b\right\}.
	\end{aligned}
\end{equation*}
By the definition of $K_s$ in \eqref{eq:KPz}, $u_s^*=K_s(z_s-Z_s^*)$ satisfies \eqref{eq:aux-ver}. If $z_s=Z_s^*$, then $p_s^*=0$ and the minimum is attained at $a=0=u_s^*$.

If $\tau=t$, then $x\leq z_t$. By Lemma~\ref{lem:invariance}, $z_s\geq Z_s^*$ on $[t,T]$, so the adjoint processes are given by \eqref{eq:aux-first} on $[t,T]$ and \eqref{eq:aux-ver} follows as above.

If $\tau=T$, we have $Z^*=Z^0$ and $u^*=0$ on $[t,T]$. In this case, $Z_T^0\geq z_T$ by continuity, so $GZ_T^0+\gamma=G(Z_T^0-z_T)\geq0$. Hence
\begin{equation*}
	p_s^*=\Phi_{s,T}(GZ_T^0+\gamma)+\int_s^T\Phi_{s,a}\lambda_a\,da\geq0,\qquad q_s^*=0.
\end{equation*}
Thus \eqref{eq:aux-ver} again holds with $u_s^*=0$.

We have thus established \eqref{eq:aux-smp} in all cases. By Lemma~\ref{lem:aux-optimality}, $u_s^*=K_s(z_s-Z_s^*)^+$ is the unique optimal control of the auxiliary problem for the initial state $x$.

We next compute the value for the initial state $x$. Since $u_s^*=0$ and $Z_s^*=Z_s^0$ for $t\leq s<\tau$, the running cost up to $\tau$ is $\int_t^\tau\lambda_sZ_s^0\,ds$. 

If $\tau<T$, then $u_s^*=K_s(z_s-Z_s^*)$ on $[\tau,T]$. Applying It\^o's formula to $\frac{1}{2}P_s(Z_s^*-z_s)^2$ on this interval, we obtain
\begin{equation*}
	\begin{aligned}
		&d\!\left[\frac{1}{2}P_s(Z_s^*-z_s)^2\right]\\
		=&\bigg[\frac{1}{2}\dot P_s(Z_s^*-z_s)^2+\frac{1}{2}P_s|D_su_s^*|^2+P_s(Z_s^*-z_s)\left(A_s(Z_s^*-z_s)+B_s^\top u_s^*-\frac{\lambda_s}{P_s}\right)\bigg]ds\\
		&+P_s(Z_s^*-z_s)(D_su_s^*)^\top dW_s\\
		=&-\left[\frac{1}{2}(u_s^*)^\top R_su_s^*+\lambda_s(Z_s^*-z_s)\right]ds+P_s(Z_s^*-z_s)(D_su_s^*)^\top dW_s,
	\end{aligned}
\end{equation*}
where the last equality follows from the equation for $P$ in \eqref{eq:KPz} and the identity
\begin{equation*}
	K_s^\top(R_s+P_sD_s^\top D_s)K_s=P_sB_s^\top K_s.
\end{equation*}

Integrating from $\tau$ to $T$, taking expectations and using that $Z_\tau^*=Z_\tau^0$ is deterministic, we obtain
\begin{equation*}
	\begin{aligned}
		&\E\!\left[\int_\tau^T\left(\lambda_sZ_s^*\!+\!\frac{1}{2}(u_s^*)^\top R_su_s^*\right)ds\!+\!
		\frac{1}{2}P_T(Z_T^*\!-\!z_T)^2\right]=\frac{1}{2}P_\tau(Z_\tau^0-z_\tau)^2\!+\!\int_\tau^T\lambda_s z_sds.
	\end{aligned}
\end{equation*}
Since $P_T=G$ and $z_T=-\frac{\gamma}{G}$, we have
\begin{equation*}
		\frac{1}{2}P_T(Z_T^*-z_T)^2=\frac{G}{2}(Z_T^*)^2+\gamma Z_T^*+\frac{\gamma^2}{2G}.
\end{equation*}
So
\begin{equation*}
	\begin{aligned}
		&\E\!\left[\int_\tau^T\left(\lambda_sZ_s^*+\frac{1}{2}(u_s^*)^\top R_su_s^*\right)ds+
		\frac{G}{2}(Z_T^*)^2+\gamma Z_T^*\right]\\
		=&\frac{1}{2}P_\tau(Z_\tau^0-z_\tau)^2+\int_\tau^T\lambda_s z_sds-\frac{\gamma^2}{2G}.
	\end{aligned}
\end{equation*}
If $\tau=T$, the same equality follows directly from the terminal cost formula above. Adding the running cost up to $\tau$ gives
\begin{equation*}
	\mathcal V(t,x)=\mathcal J(t,x;u^*)
	=\int_t^\tau\lambda_sZ_s^0\,ds+\frac{1}{2}P_\tau(Z_\tau^0-z_\tau)^2+c_\tau
	=w(t,x).
\end{equation*}

Finally, let $\xi\in L^2(\mathcal F_t;\R)$. Under the deterministic feedback \eqref{eq:aux-feedback}, the closed-loop state is Markov. First suppose that $\xi=\sum_{i=1}^n x_i\mathbf{1}_{A_i}$, where $(A_i)_{i=1}^n$ is an $\mathcal F_t$-measurable partition of $\Omega$.  \eqref{eq:aux-smp} holds on each $A_i$ and $u^*$ is optimal. For general $\xi$, approximate $\xi$ in $L^2$ by simple random variables. By stability of the state equation the unique optimal control is still given by \eqref{eq:aux-feedback} with $Z_t^*=\xi$. 

For a deterministic initial state $x$, the pair $(Z^{*,t,x},u^{*,t,x})$ depends only on the Brownian increments after $t$ and is therefore independent of $\mathcal F_t$. Since $\xi$ is $\mathcal F_t$-measurable, we have 
\begin{equation*}
	\begin{aligned}
		\mathcal V(t,\xi)
		&=\mathcal J(t,\xi;u^*)\\
		&=\E\!\left[\E\!\left[
		\int_t^T\left(\lambda_sZ_s^*+\frac{1}{2}(u_s^*)^\top R_su_s^*\right)ds
		+\frac{G}{2}(Z_T^*)^2+\gamma Z_T^*
		\,\middle|\,\mathcal F_t\right]\right]\\
		&=\E\!\left[\left.\mathcal J(t,x;u^{*,t,x})\right|_{x=\xi}\right]
		=\E\!\left[w(t,\xi)\right].
	\end{aligned}
\end{equation*}
\end{proof}
\section{Solution of the original mean-field problem}\label{sec:mf-solution}

Let $u^*$ be the unique optimal control of the original mean-field problem with initial condition $(t,\xi)$ and let $X^*$ and $(p^*,q^*)$ be the corresponding state and adjoint processes. As in \eqref{eq:fixed-data}, set
\begin{equation*}
	m_s=\E[X_s^*],\qquad
	\lambda_s=\bar A_s\E[p_s^*]+\bar Q_s\E[X_s^*]+F_s,\qquad
	\gamma=\bar G\E[X_T^*]+H.
\end{equation*}

Throughout this section, we impose the following assumption.

\noindent\textbf{(A$'$)} Assumption~(A) holds and the initial state
$\xi\in L^2(\mathcal F_t;\R)$ satisfies $\E[\xi]\geq0$.

This assumption ensures that $\lambda_s\geq0$ for almost every $s\in[t,T]$ so that Theorem~\ref{thm:aux-optimal} applies to the corresponding auxiliary problem.

In fact, for any $u\in\mathcal U^\Gamma_{t,T}$, taking expectations in \eqref{eq:state} gives
\begin{equation*}
	d(\E[X_s])=\left((A_s+\bar A_s)\E[X_s]+B_s^\top\E[u_s]\right)ds,\quad\E[X_t]=\E[\xi].
\end{equation*}
For every $s\in[t,T]$, Assumption~(A.iii) and $\E[\xi]\geq 0$ give
\begin{equation*}
	\E[X_s]=\exp\left(\int_t^s(A_a+\bar A_a)da\right)\E[\xi]
	+\int_t^s\exp\left(\int_a^s(A_b+\bar A_b)db\right)B_a^\top\E[u_a]da\geq0.
\end{equation*}
Similarly,
\begin{equation*}
	-\frac{d}{ds}\E[p_s^*]=(A_s+\bar A_s)\E[p_s^*]+\bar Q_s m_s+F_s,\qquad \E[p_T^*]=(G+\bar G)m_T+H.
\end{equation*}
Since $m_s=\E[X_s^*]\geq0$, both the terminal value and the term $\bar Q_s m_s+F_s$ are nonnegative by Assumption~(A). It follows that $\E[p_s^*]\geq0$ on $[t,T]$ and hence $\lambda_s\geq0$ for all $s\in[t,T]$.

Now system \eqref{eq:KPz} becomes
\begin{equation*}
	\left\{
	\begin{aligned}
		K_s&=\argmin_{a\in\Gamma}\left\{\frac{1}{2}a^\top(R_s+P_sD_s^\top D_s)a-P_sB_s^\top a\right\},\\
		\dot P_s&=-2A_sP_s+P_sB_s^\top K_s,\qquad P_T=G,\\
		\dot z_s&=A_sz_s+\bar A_s\E[X_s^*]+\frac{\bar A_s\E[p_s^*]+\bar Q_s\E[X_s^*]+F_s}{P_s},
		\qquad z_T=-\frac{\bar G\E[X_T^*]+H}{G}.
	\end{aligned}
	\right.
\end{equation*}
By Lemma~\ref{lem:aux-optimality} and Theorem~\ref{thm:aux-optimal}, the optimal control is given by
\begin{equation}\label{eq:mf-feedback}
	u_s^*=K_s(z_s-X_s^*)^+,\qquad s\in[t,T].
\end{equation}

In \eqref{eq:mf-feedback}, the threshold $z$ still depends on the expectations of the optimal state $X^*$ and the adjoint process $p^*$.
These expectations satisfy
\begin{equation*}
	\begin{aligned}
		&\frac{d}{ds}\E[p_s^*]=-(A_s+\bar A_s)\E[p_s^*]-\bar Q_s\E[X_s^*]-F_s,
		\qquad \E[p_T^*]=(G+\bar G)\E[X_T^*]+H.\\
		&\frac{d}{ds}\E[X_s^*]=(A_s+\bar A_s)\E[X_s^*]+B_s^\top K_s\,\E\!\left[(z_s-X_s^*)^+\right],
		\qquad \E[X_t^*]=\E[\xi].
	\end{aligned}
\end{equation*}
To derive an equation for $\ell_s=\E[(z_s-X_s^*)^+]$, we use the exit time $\tau(t,\xi)$ defined in \eqref{eq:tau}.

For $(t,\xi)\in[0,T]\times L^2(\mathcal{F}_t)$, let $\mu=\mathbb P_\xi$ and $F_\mu(y)=\mu((-\infty,y])$. We give the following deterministic system on $[t,T]$:
\begin{equation}\label{eq:mf-system}
	\left\{
	\begin{aligned}
		K_s&=\argmin_{a\in\Gamma}\left\{\frac{1}{2}a^\top(R_s+P_sD_s^\top D_s)a-P_sB_s^\top a\right\},\\
		\dot P_s&=-2A_sP_s+P_sB_s^\top K_s,
		& P_T&=G,\\
		\dot m_s&=(A_s+\bar A_s)m_s+B_s^\top K_s\ell_s,
		& m_t&=\int_{\R}x\,\mu(dx),\\
		\dot r_s&=-(A_s+\bar A_s)r_s-\bar Q_sm_s-F_s,
		& r_T&=(G+\bar G)m_T+H,\\
		\dot z_s&=A_sz_s+\bar A_sm_s+\frac{\bar A_sr_s+\bar Q_sm_s+F_s}{P_s},
		& z_T&=-\frac{\bar Gm_T+H}{G},\\
		\dot\eta_s&=\Phi_{t,s}^{-1}\frac{\bar A_sr_s+\bar Q_sm_s+F_s}{P_s},
		& \eta_t&=0,\\
		\dot\ell_s&=(A_s-B_s^\top K_s)\ell_s+\frac{\bar A_sr_s+\bar Q_sm_s+F_s}{P_s}F_\mu(z_t+\eta_s),
		& \ell_t&=\int_{\R}(z_t-x)^+\mu(dx).
	\end{aligned}
	\right.
\end{equation}
The following theorem establishes the well-posedness of \eqref{eq:mf-system} and identifies the optimal control and value.
\begin{theorem}\label{thm:mf-solution}
	Suppose that Assumption (A$'$) holds. Fix an admissible initial pair $(t,\xi)$ and set $\mu=\mathbb P_\xi$. System~\eqref{eq:mf-system} admits a unique solution $(K,P,m,r,z,\eta,\ell)$ on $[t,T]$. The function $K$ is bounded and measurable. The remaining components
	are absolutely continuous, and $P_s>0$ for all $s\in[t,T]$.
	
	The unique optimal control of the original mean-field linear-quadratic problem is given by
	\begin{equation*}
		u_s^*=K_s(z_s-X_s^*)^+,\qquad s\in[t,T],
	\end{equation*}
	where $X^*$ is the corresponding closed-loop state with initial condition $X_t^*=\xi$. Moreover, let $(p^*,q^*)$ be the solution of the adjoint equation under $(X^*,u^*)$. Then
	\begin{equation}\label{eq:mrl}
		m_s=\E[X_s^*],\qquad r_s=\E[p_s^*],\qquad
		\ell_s=\E\left[(z_s-X_s^*)^+\right],\qquad s\in[t,T].
	\end{equation}
	
	Set $\lambda_s=\bar A_sr_s+\bar Q_sm_s+F_s$ and $\gamma=\bar Gm_T+H$. Let $w^{m,\lambda,\gamma}$ be the auxiliary value function from Theorem~\ref{thm:aux-optimal}. Then
	\begin{equation*}
		\begin{aligned}
			V(t,\xi)
			&=\int_{\R}w^{m,\lambda,\gamma}(t,x)\,\mu(dx)-\int_t^T\left(\bar A_sr_sm_s+\frac{1}{2}\bar Q_sm_s^2\right)ds-\frac{\bar G}{2}m_T^2.
		\end{aligned}
	\end{equation*}
	In particular, $V(t,\xi)$ depends on $\xi$ only through its law.
\end{theorem}
\begin{proof}
	We first construct a solution of \eqref{eq:mf-system} from the optimal control of the original problem. By Lemma~\ref{lem:KPz}, the first two equations of \eqref{eq:mf-system} uniquely determine $K$ and $P$, with $P_s>0$ on $[t,T]$. Let $u^*$ be the optimal control given by Proposition~\ref{prop:optimal-existence}, with corresponding state $X^*$ and adjoint processes $(p^*,q^*)$. Set
	\begin{equation*}
		m_s=\E[X_s^*],\qquad r_s=\E[p_s^*],\qquad
		\lambda_s=\bar A_sr_s+\bar Q_sm_s+F_s,\qquad \gamma=\bar Gm_T+H.
	\end{equation*}
	For these data, $\lambda_s\geq0$ by the argument at the beginning of this section and Lemma~\ref{lem:aux-optimality} shows that the auxiliary problem and the original mean-field problem have the same optimal control $u^*$ and the auxiliary optimal state $Z^*$ satisfies $Z^*=X^*$. Let $z$ be the corresponding threshold in \eqref{eq:KPz}. By Theorem~\ref{thm:aux-optimal}, $u_s^*=K_s(z_s-Z_s^*)^+$. Define
	\begin{equation*}
		\eta_s=\int_t^s\Phi_{t,a}^{-1}\frac{\lambda_a}{P_a}da,\qquad
		\ell_s=\E\left[(z_s-X_s^*)^+\right]=\E\left[(z_s-Z_s^*)^+\right].
	\end{equation*}
	
	We now show that $(K,P,m,r,z,\eta,\ell)$ solves \eqref{eq:mf-system}. Taking expectations in the state equation \eqref{eq:state} and the adjoint equation \eqref{eq:adjoint} gives the equations for $m$ and $r$, together with their boundary conditions. The equation and terminal condition for $z$ follow from \eqref{eq:KPz} and the equation and initial condition for $\eta$ follow from its definition. It remains to verify the equation for $\ell$.
	
	Set $L_s=(z_s-Z_s^*)^+$. By \eqref{eq:zero-gap}, we have
	\begin{equation*}
		\tau=\inf\{s\in[t,T]:z_s\geq Z_s^0\}\wedge T=\inf\{s\in[t,T]:\xi\leq z_t+\eta_s\}\wedge T.
	\end{equation*}
	Here $Z^0$ is the zero-control state in \eqref{eq:zero-control} with $Z_t^0=\xi$, and $\tau$ is a stopping time. As in the proof of Theorem~\ref{thm:aux-optimal}, we have $Z_s^*=Z_s^0>z_s$ and hence $L_s=0$ for $t\leq s<\tau$. On $\{\tau<T\}$, we have $z_\tau\geq Z_\tau^*$, so Lemma~\ref{lem:invariance} gives $z_s\geq Z_s^*$ and hence $L_s=z_s-Z_s^*$ for every $s\in[\tau,T]$. Subtracting \eqref{eq:aux-state} from the equation for $z$ in \eqref{eq:KPz} and using $u_s^*=K_sL_s$ from \eqref{eq:aux-feedback}, we obtain
	\begin{equation*}
		\begin{aligned}
			dL_s
			&=\left(A_sz_s+\bar A_sm_s+\frac{\lambda_s}{P_s}\right)ds
			-\left(A_sZ_s^*+\bar A_sm_s+B_s^\top u_s^*\right)ds
			-(D_su_s^*)^\top dW_s\\
			&=\left[(A_s-B_s^\top K_s)L_s+\frac{\lambda_s}{P_s}\right]ds
			-L_s(D_sK_s)^\top dW_s.
		\end{aligned}
	\end{equation*}
	On $\{\tau=T\}$, continuity gives $L_s=L_t$ for every $s\in[t,T]$. Both integrals from $s\wedge\tau$ to $s$ below then vanish because
	$s\wedge\tau=s$. Fix $s\in[t,T]$. Since $L_r=0$ for $t\leq r<\tau$, we have $L_r\mathbf{1}_{\{\tau\leq r\}}=L_r$ for all $r\in[t,s]$. Hence
	\begin{equation*}
		\begin{aligned}
			L_s&=(z_t-\xi)^+
			+\int_{s\wedge\tau}^s\left[(A_r-B_r^\top K_r)L_r+\frac{\lambda_r}{P_r}\right]dr-\int_{s\wedge\tau}^s L_r(D_rK_r)^\top dW_r\\
			&=(z_t-\xi)^++\int_{t}^s\left[(A_r-B_r^\top K_r)L_r+\frac{\lambda_r}{P_r}\mathbf{1}_{\{\tau\leq r\}}\right]dr-\int_{t}^s L_r(D_rK_r)^\top dW_r
		\end{aligned}
	\end{equation*}
	Since $\eta$ is continuous and nondecreasing, for every $s\in[t,T)$,
	\begin{equation*}
		\E[\mathbf{1}_{\{\tau\leq s\}}]=\mathbb P(\tau\leq s)=\mathbb P(\xi\leq z_t+\eta_s)=F_\mu(z_t+\eta_s).
	\end{equation*}
	Then taking expectations, we obtain
	\begin{equation}\label{eq:mean-positive-part}
		\left\{
		\begin{aligned}
			\dot\ell_s&=(A_s-B_s^\top K_s)\ell_s+\frac{\lambda_s}{P_s}F_\mu(z_t+\eta_s),
			\qquad \text{for a.e. }s\in[t,T],\\
			\ell_t&=\E\left[(z_t-\xi)^+\right]=\int_{\R}(z_t-x)^+\mu(dx).
		\end{aligned}
		\right.
	\end{equation}
	Thus \eqref{eq:mean-positive-part} gives the last equation of \eqref{eq:mf-system} and its initial condition. This proves existence.
	
	Next, fix any solution $(K,P,m,r,z,\eta,\ell)$ of \eqref{eq:mf-system}. We show that
	\begin{equation*}
		m_s=\E[X_s^*],\qquad r_s=\E[p_s^*],\qquad \ell_s=\E\left[(z_s-X_s^*)^+\right],
	\end{equation*}
	and that the unique optimal control of the original mean-field problem is given by $u_s^*=K_s(z_s-X_s^*)^+$.
	
	Set $\lambda_s=\bar A_sr_s+\bar Q_sm_s+F_s$ and $\gamma=\bar Gm_T+H$. To apply Theorem~\ref{thm:aux-optimal}, we first verify that $\lambda_s\geq0$. Let $Z^0$ be the zero-control state in \eqref{eq:zero-control} for this choice of $m$, with $Z_t^0=\xi$. By \eqref{eq:zero-gap},
	\begin{equation*}
		\ell_s^0:=\E\left[(z_s-Z_s^0)^+\right]
		=\Phi_{t,s}\int_{\R}(z_t+\eta_s-x)^+\mu(dx).
	\end{equation*}
	Here $\Phi_{t,s}=\exp\!\left(\int_t^s A_a\,da\right)$. For each $x\in\R$, we have
	\begin{equation*}
		\frac{d}{ds}(z_t+\eta_s-x)^+=\mathbf{1}_{\{x\leq z_t+\eta_s\}}\dot\eta_s=\mathbf{1}_{\{x\leq z_t+\eta_s\}}\Phi_{t,s}^{-1}\frac{\lambda_s}{P_s}
		\qquad\text{for a.e. }s\in[t,T].
	\end{equation*}
	So we obtain
	\begin{equation*}
		\begin{aligned}
			\dot\ell_s^0
			&=A_s\Phi_{t,s}\int_{\R}(z_t+\eta_s-x)^+\mu(dx)
			+\Phi_{t,s}F_\mu(z_t+\eta_s)\dot\eta_s\\
			&=A_s\ell_s^0+\frac{\lambda_s}{P_s}F_\mu(z_t+\eta_s),
			\quad\text{for a.e. }s\in[t,T],
		\end{aligned}
	\end{equation*}
	with $\ell_t^0=\int_{\R}(z_t-x)^+\mu(dx)=\ell_t$.
	Set $\bar\ell_s=\ell_s^0-\ell_s$. Subtracting the equation for $\ell$ and then using the equation for $m$ in \eqref{eq:mf-system} gives
	\begin{equation*}
		\begin{aligned}
			\dot{\bar\ell}_s&=(A_s-B_s^\top K_s)\bar\ell_s+B_s^\top K_s\ell_s^0,
			&\bar\ell_t&=0,\\
			\frac{d}{ds}(m_s-\bar\ell_s)&=(A_s+\bar A_s)(m_s-\bar\ell_s)+\bar A_s\bar\ell_s,
			&m_t-\bar\ell_t&=\E[\xi]\geq0.
		\end{aligned}
	\end{equation*}
	Since $B_s\in\Gamma^*$, $K_s\in\Gamma$ and $\ell_s^0\geq0$, the first equation gives $\bar\ell_s\geq0$. As $\bar A_s\geq0$, the second gives $m_s\geq\bar\ell_s\geq0$.
	For $r$, both $r_T=(G+\bar G)m_T+H$ and $\bar Q_sm_s+F_s$ are nonnegative. Hence $r_s\geq0$ and consequently $\lambda_s\geq0$.
	
	We now consider the auxiliary problem with the corresponding data $(m,\lambda,\gamma)$, where $\lambda_s=\bar A_sr_s+\bar Q_sm_s+F_s$ and $\gamma=\bar Gm_T+H$. For these data, the equations for $K$, $P$ and $z$ in \eqref{eq:mf-system} are precisely those in \eqref{eq:KPz}. By Lemma \ref{lem:KPz} and Theorem~\ref{thm:aux-optimal}, the unique optimal control of the auxiliary problem is
	\begin{equation*}
		u_s=K_s(z_s-Z_s)^+,
	\end{equation*}
	where $Z$ is the corresponding closed-loop state with $Z_t=\xi$. Let $(p,q)$ solve the auxiliary adjoint equation \eqref{eq:aux-adjoint} for this control and set
	\begin{equation*}
		\widehat\ell_s=\E\left[(z_s-Z_s)^+\right],\qquad \widehat m_s=\E[Z_s],\qquad \widehat r_s=\E[p_s].
	\end{equation*}
	Repeating the calculation leading to \eqref{eq:mean-positive-part} with $L_s=(z_s-Z_s)^+$ shows that $\widehat\ell$ satisfies the same linear equation and initial condition as $\ell$. Hence $\widehat\ell=\ell$. Taking expectations in \eqref{eq:aux-state} and using $u_s=K_s(z_s-Z_s)^+$, we obtain
	\begin{equation*}
		\begin{aligned}
			\dot{\widehat m}_s
			&=A_s\widehat m_s+\bar A_sm_s+B_s^\top\E[u_s]=A_s\widehat m_s+\bar A_sm_s+B_s^\top K_s\widehat\ell_s,
			\qquad \widehat m_t=\E[\xi].
		\end{aligned}
	\end{equation*}
	Comparing this with the equation for $m$ in \eqref{eq:mf-system} and using $\widehat\ell=\ell$, we get
	\begin{equation*}
		\begin{aligned}
			\frac{d}{ds}(\widehat m_s-m_s)
			&=A_s(\widehat m_s-m_s)+B_s^\top K_s(\widehat\ell_s-\ell_s)=A_s(\widehat m_s-m_s),\qquad \widehat m_t-m_t=0.
		\end{aligned}
	\end{equation*}
	Thus $\widehat m=m$ on $[t,T]$. Similarly, taking expectations in \eqref{eq:aux-adjoint} and subtracting the equation for $r$ gives
	\begin{equation*}
		\frac{d}{ds}(\widehat r_s-r_s)=-A_s(\widehat r_s-r_s),\qquad
		\widehat r_T-r_T=G(\widehat m_T-m_T)=0.
	\end{equation*}
	It follows that $\widehat r=r$.
	
	We have therefore shown that
	\begin{equation*}
		m_s=\E[Z_s],\qquad \lambda_s=\bar A_s\E[p_s]+\bar Q_s\E[Z_s]+F_s,\qquad \gamma=\bar G\E[Z_T]+H.
	\end{equation*}
	Substituting these identities into \eqref{eq:aux-state} and \eqref{eq:aux-adjoint} shows that $Z$ and $(p,q)$ satisfy the original state equation \eqref{eq:state} and adjoint equation \eqref{eq:adjoint} under $u$. Since $u$ is optimal for the auxiliary problem, it satisfies \eqref{eq:aux-smp} by Lemma~\ref{lem:aux-optimality}. This is precisely the optimality condition \eqref{eq:vi} for the original problem. 
	
	By Proposition~\ref{prop:smp}, $u$ is optimal for the original problem and Proposition~\ref{prop:optimal-existence} gives $u=u^*$. By uniqueness of the state and adjoint equations, $Z=X^*$ and $(p,q)=(p^*,q^*)$. This proves \eqref{eq:mrl} for $m,r,\ell$ and the representation $u_s^*=K_s(z_s-X_s^*)^+$. This also proves uniqueness for \eqref{eq:mf-system}. Indeed, $K$ and $P$ are uniquely determined by the first two equations, by Lemma~\ref{lem:KPz}. Any solution yields the same optimal control $u^*$ and hence the same state and adjoint processes, so $m$ and $r$ are uniquely determined. With $P,m,r$ fixed, the linear terminal value problem for $z$ has a unique solution. Finally, the equation for $\eta$ and the identity $\ell_s=\E[(z_s-X_s^*)^+]$ uniquely determine $\eta$ and $\ell$.
	
	Finally, for the data $(m,\lambda,\gamma)$ in \eqref{eq:fixed-data},
	Lemma~\ref{lem:aux-optimality} and Theorem~\ref{thm:aux-optimal} give
	\begin{equation*}
		\mathcal J^{m,\lambda,\gamma}(t,\xi;u^*)
		=\E\left[w^{m,\lambda,\gamma}(t,\xi)\right]
		=\int_{\R}w^{m,\lambda,\gamma}(t,x)\mu(dx),
		\qquad \mu=\mathbb P_\xi.
	\end{equation*}
	Since $Z^*=X^*$ and $m_s=\E[X_s^*]$, comparing \eqref{eq:cost} with \eqref{eq:aux-cost} yields
	\begin{equation*}
		\begin{aligned}
			V(t,\xi)
			&=J(t,\xi;u^*)\\
			&=\mathcal J^{m,\lambda,\gamma}(t,\xi;u^*)
			+\int_t^T\left[(F_s-\lambda_s)m_s+\frac{\bar Q_s}{2}m_s^2\right]ds
			+(H-\gamma)m_T+\frac{\bar G}{2}m_T^2\\
			&=\int_{\R}w^{m,\lambda,\gamma}(t,x)\mu(dx)
			-\int_t^T\left(\bar A_sr_sm_s+\frac{\bar Q_s}{2}m_s^2\right)ds
			-\frac{\bar G}{2}m_T^2,
		\end{aligned}
	\end{equation*}
	where the last equality follows from $\lambda_s=\bar A_sr_s+\bar Q_sm_s+F_s$ and $\gamma=\bar Gm_T+H$. Since \eqref{eq:mf-system} is determined by $t$ and $\mu$, the value $V(t,\xi)$ depends on $\xi$ only through its law.
\end{proof}

Theorem~\ref{thm:mf-solution} gives a direct representation of the optimal control for the mean-field linear-quadratic problem with conic input constraints. The threshold $z$ in this representation is determined by \eqref{eq:mf-system} for the initial time $t$ and the initial law $\mathbb P_\xi$. In the next theorem, we use the dynamic programming principle to express $u_s^*$ in feedback form as a deterministic function of $s$, the current state $X_s^*$ and its law $\mathbb P_{X_s^*}$.

For each initial time $s$ and each $\nu\in\mathcal P_2(\R)$ with $\int_{\R}x\nu(dx)\geq0$, consider \eqref{eq:mf-system} with initial data $(s,\nu)$. Denote the threshold component of its unique solution by $z^{s,\nu}=(z_r^{s,\nu})_{r\in[s,T]}$ and define
\begin{equation*}
	\zeta(s,\nu)=z_s^{s,\nu}.
\end{equation*}

\begin{theorem}\label{thm:mf-feedback}
	Suppose that Assumption (A$'$) holds. Fix an initial time $t$ and $\xi\in L^2(\mathcal F_t;\R)$ with $\E[\xi]\geq0$ and set $\mu=\mathbb P_\xi$. Let $u^{t,\xi,*}$ be the unique optimal control of the original mean-field problem and write $X^{t,\xi;u^*}=X^{t,\xi;u^{t,\xi,*}}$ for the corresponding state. Then
	\begin{equation*}
		z_s^{t,\mu}=\zeta\bigl(s,\mathbb P_{X_s^{t,\xi;u^*}}\bigr),
		\qquad \text{for a.e. }s\in[t,T].
	\end{equation*}
	Consequently, the optimal control admits the feedback representation
	\begin{equation*}
		u_s^{t,\xi,*}=\widehat u\bigl(s,X_s^{t,\xi;u^*},\mathbb P_{X_s^{t,\xi;u^*}}\bigr),
		\qquad ds d\mathbb P\text{-a.e.},
	\end{equation*}
	where $\widehat u$ is the deterministic feedback function given by
	\begin{equation*}
		\widehat u(s,x,\nu)=K_s\bigl(\zeta(s,\nu)-x\bigr)^+.
	\end{equation*}
\end{theorem}

\begin{proof}
	Fix a deterministic time $\rho\in[t,T]$. For any $u\in\mathcal U^\Gamma_{t,T}$, define $v\in\mathcal U^\Gamma_{\rho,T}$ by $v_s=u_s$ for $s\in[\rho,T]$. By the uniqueness of the state equation \eqref{eq:state},
	\begin{equation}\label{eq:flow}
		X_s^{t,\xi;u}=X_s^{\rho,X_\rho^{t,\xi;u};v},
		\qquad s\in[\rho,T],\quad \mathbb P\text{-a.s.}
	\end{equation}
	For any $v\in\mathcal U^\Gamma_{\rho,T}$, define
	$\bar u\in\mathcal U^\Gamma_{t,T}$ by
	$\bar u_s=u_s^{t,\xi,*}\mathbf{1}_{\{t\leq s<\rho\}}
	+v_s\mathbf{1}_{\{\rho\leq s\leq T\}}$.
	By \eqref{eq:flow}, $X_s^{t,\xi;\bar u}=X_s^{t,\xi;u^*}$ on $[t,\rho]$
	and $X_s^{t,\xi;\bar u}=X_s^{\rho,X_\rho^{t,\xi;u^*};v}$ on $[\rho,T]$.
	Let $C_{t,\rho}$ denote the common running cost on $[t,\rho]$,
	\begin{equation*}
		\begin{aligned}
			C_{t,\rho}
			&=\frac{1}{2}\E\Bigg[\int_t^\rho\Bigl\{
			\bar Q_r(\E[X_r^{t,\xi;u^*}])^2+2F_rX_r^{t,\xi;u^*}+(u_r^{t,\xi,*})^\top R_ru_r^{t,\xi,*}\Bigr\}dr\Bigg].
		\end{aligned}
	\end{equation*}
	Splitting \eqref{eq:cost} at $\rho$ gives
	\begin{equation*}
		\begin{aligned}
			J(t,\xi;\bar u)
			&=C_{t,\rho}+J(\rho,X_\rho^{t,\xi;u^*};v),\\
			J(t,\xi;u^{t,\xi,*})
			&=C_{t,\rho}+J(\rho,X_\rho^{t,\xi;u^*};u^{t,\xi,*}).
		\end{aligned}
	\end{equation*}
	So we have
	\begin{equation*}
		\begin{aligned}
			0&\leq J(t,\xi;\bar u)-J(t,\xi;u^{t,\xi,*})=J\bigl(\rho,X_\rho^{t,\xi;u^*};v\bigr)-J\bigl(\rho,X_\rho^{t,\xi;u^*};u^{t,\xi,*}\bigr).
		\end{aligned}
	\end{equation*}
	Since $v$ is arbitrary, $u^{t,\xi,*}$ is optimal for the initial pair $(\rho,X_\rho^{t,\xi;u^*})$ on $[\rho,T]$. By Proposition~\ref{prop:optimal-existence}, $u^{t,\xi,*}=u^{\rho,X_\rho^{t,\xi;u^*},*}$ on $[\rho,T]$.
	
	Denote the adjoint processes corresponding to $u^{t,\xi,*}$ by $(p^{t,\xi;u^*},q^{t,\xi;u^*})$. Since the two optimal states coincide on $[\rho,T]$, the corresponding adjoint equations \eqref{eq:adjoint} on this interval have the same driver and the same terminal value $GX_T^{t,\xi;u^*}+\bar G\E[X_T^{t,\xi;u^*}]+H$. Their solutions therefore coincide by uniqueness. Set $\nu=\mathbb P_{X_\rho^{t,\xi;u^*}}$. By Theorem~\ref{thm:mf-solution}, the following identities hold for every $s\in[\rho,T]$.
	\begin{equation*}
		\begin{aligned}
			m_s^{t,\mu}
			&=\E[X_s^{t,\xi;u^*}]
			=\E[X_s^{\rho,X_\rho^{t,\xi;u^*};u^*}]=m_s^{\rho,\nu},\\
			r_s^{t,\mu}
			&=\E[p_s^{t,\xi;u^*}]
			=\E[p_s^{\rho,X_\rho^{t,\xi;u^*};u^*}]=r_s^{\rho,\nu}.
		\end{aligned}
	\end{equation*}
	
	Finally, since $P$ is independent of the initial data by Lemma~\ref{lem:KPz}, subtracting the two threshold equations in \eqref{eq:mf-system} yields
	\begin{equation*}
		\frac{d}{ds}\bigl(z_s^{t,\mu}-z_s^{\rho,\nu}\bigr)
		=A_s\bigl(z_s^{t,\mu}-z_s^{\rho,\nu}\bigr),\qquad
		z_T^{t,\mu}-z_T^{\rho,\nu}=0.
	\end{equation*}
	Hence $z_s^{t,\mu}=z_s^{\rho,\nu}$ for all $s\in[\rho,T]$. Taking $s=\rho$ and using the definition of $\zeta$, we obtain
	\begin{equation*}
		z_\rho^{t,\mu}=z_\rho^{\rho,\nu}=\zeta(\rho,\nu)
		=\zeta\bigl(\rho,\mathbb P_{X_\rho^{t,\xi;u^*}}\bigr).
	\end{equation*}
	Since $\rho$ was arbitrary, the representation in Theorem~\ref{thm:mf-solution} gives
	\begin{equation*}
		\begin{aligned}
			u_s^{t,\xi,*}=
			\widehat u\bigl(s,X_s^{t,\xi;u^*},\mathbb P_{X_s^{t,\xi;u^*}}\bigr)=K_s\bigl(\zeta(s,\mathbb P_{X_s^{t,\xi;u^*}})-X_s^{t,\xi;u^*}\bigr)^+,
			\quad ds d\mathbb P\text{-a.e.}
		\end{aligned}
	\end{equation*}
\end{proof}

\begin{remark}\label{rem:relax}
	Suppose that we add $\frac{1}{2}\E\left[\int_t^T Q_sX_s^2ds\right]$ to the cost functional \eqref{eq:cost}, where $Q$ is bounded, deterministic and nonnegative. Denote the resulting value function by $V_Q$. We retain the other assumptions in (A$'$), with the sign conditions on $F$ and $H$ replaced by the conditions below.
	
	Let $\mu=\mathbb P_\xi$ and write
	\begin{equation*}
		\lambda_s=\bar A_sr_s+\bar Q_sm_s+F_s,\qquad
		\gamma=\bar Gm_T+H,\qquad
		\beta_s=Q_sz_s+\lambda_s.
	\end{equation*}
	The corresponding deterministic system is
	\begin{equation*}
		\left\{
		\begin{aligned}
			K_s&=\argmin_{a\in\Gamma}
			\left\{\frac{1}{2}a^\top(R_s+P_sD_s^\top D_s)a-P_sB_s^\top a\right\},\\
			\dot P_s&=-2A_sP_s-Q_s+P_sB_s^\top K_s,
			& P_T&=G,\\
			\dot m_s&=(A_s+\bar A_s)m_s+B_s^\top K_s\ell_s,
			& m_t&=\int_{\R}x\mu(dx),\\
			\dot r_s&=-(A_s+\bar A_s)r_s-(Q_s+\bar Q_s)m_s-F_s,
			& r_T&=(G+\bar G)m_T+H,\\
			\dot z_s&=A_sz_s+\bar A_sm_s+\frac{\beta_s}{P_s},
			& z_T&=-\frac{\gamma}{G},\\
			\dot\eta_s&=\Phi_{t,s}^{-1}\frac{\beta_s}{P_s},
			& \eta_t&=0,\\
			\dot\ell_s&=(A_s-B_s^\top K_s)\ell_s
			+\frac{\beta_s}{P_s}F_\mu(z_t+\eta_s),
			& \ell_t&=\int_{\R}(z_t-x)^+\mu(dx).
		\end{aligned}
		\right.
	\end{equation*}
	
	When $Q=0$, the assumptions $F_s\geq0$ and $H\geq0$ ensure that $\lambda_s\geq0$, which gives the invariance property in Lemma~\ref{lem:invariance}. For general $Q\geq0$, the corresponding condition is $\beta_s\geq0$ for almost every $s\in[t,T]$. The argument with $\ell^0-\ell$ in the proof of Theorem~\ref{thm:mf-solution} still gives $m_s\geq0$. We give two cases in which $\beta_s\geq0$ follows.
	
	\begin{enumerate}
		\item[(i)] Suppose that $Q=\bar A=F=0$. Then $\beta_s=\bar Q_sm_s\geq0$ for every $H\in\R$, including $H<0$. This case includes the mean--variance portfolio selection problem in the next section, in which the wealth equation contains no mean-field term.
		
		\item[(ii)] Suppose that $Q_s\equiv Q>0$ and $F_s\equiv F\geq0$ are constants. Assume that $\bar A=\bar Q=0$, $A_s\geq0$, $-G\leq\bar G\leq0$ and $GF\geq QH$. Then $\beta_s=Qz_s+F$ satisfies
		\begin{equation*}
			\dot\beta_s=\left(A_s+\frac{Q}{P_s}\right)\beta_s-A_sF,\qquad
			\beta_T=F-\frac{Q}{G}(\bar Gm_T+H)\geq0.
		\end{equation*}
		Since $A_sF\geq0$, solving this equation backward gives $\beta_s\geq0$ on $[t,T]$.
	\end{enumerate}
	Under either condition, the unique optimal control is
	\begin{equation*}
		u_s^*=K_s(z_s-X_s^*)^+,
	\end{equation*}
	where $X^*$ is the corresponding closed-loop state. For $x\in\R$, let $Z^{0,x}$ be the zero-control state in \eqref{eq:zero-control} with $Z_t^{0,x}=x$ and set $\tau_x=\inf\{s\in[t,T]:z_t+\eta_s\geq x\}\wedge T$. The auxiliary value function is
	\begin{equation*}
		\begin{aligned}
			w_Q(t,x)
			&=\int_t^{\tau_x}\left(\frac{1}{2}Q_s(Z_s^{0,x})^2
			+\lambda_sZ_s^{0,x}\right)ds+\frac{1}{2}P_{\tau_x}(Z_{\tau_x}^{0,x}-z_{\tau_x})^2\\
			&\quad{}+\int_{\tau_x}^T\left(\frac{1}{2}Q_sz_s^2+\lambda_sz_s\right)ds
			-\frac{\gamma^2}{2G}.
		\end{aligned}
	\end{equation*}
	The value function of the original mean-field problem is
	\begin{equation*}
		V_Q(t,\xi)=\int_{\R}w_Q(t,x)\mu(dx)
		-\int_t^T\left(\bar A_sr_sm_s+\frac{1}{2}\bar Q_sm_s^2\right)ds
		-\frac{\bar G}{2}m_T^2.
	\end{equation*}
	
\end{remark}

\section{Constrained mean--variance portfolio selection}

Consider a market with one risk-free bond and $k$ stocks whose prices satisfy
\begin{equation*}
	\left\{
	\begin{aligned}
		dS_s^0&=\rho_s S_s^0 ds,\qquad S_0^0=1,\\
		dS_s^i&=S_s^i\big(b_s^i ds+\sum_{j=1}^d D_s^{ji}dW_s^j\big),
		\qquad S_0^i>0,\quad i=1,\ldots,k.
	\end{aligned}
	\right.
\end{equation*}

Short selling is prohibited for each of the $k$ stocks, so $\Gamma=\R_+^k$. Let $B_s=(b_s^1-\rho_s,\ldots,b_s^k-\rho_s)^\top$ with strictly positive components and $D_s=(D_s^{ji})\in\R^{d\times k}$. Assume that the market coefficients are bounded deterministic measurable functions and $D_s^\top D_s\geq\delta I_k$ for some $\delta>0$.

Fix $t\in[0,T)$ and $\xi\in L^2(\mathcal F_t;\R)$ with $\E[\xi]\geq0$. Let $u_s^i$ denote the amount invested in stock $i$ at time $s$. The self-financing wealth equation and the mean--variance objective are
\begin{equation*}
	\begin{aligned}
		dX_s&=(\rho_sX_s+B_s^\top u_s)ds+(D_su_s)^\top dW_s,\qquad X_t=\xi,\\
		V(t,\xi)&=\inf_{u\in\mathcal U^\Gamma_{t,T}}
		\left\{\frac{\alpha}{2}\operatorname{Var}(X_T^u)-\beta\E[X_T^u]\right\},\qquad \alpha,\beta>0.
	\end{aligned}
\end{equation*}
Here $A=\rho$, $\bar A=Q=\bar Q=F=R=0$, $G=-\bar G=\alpha$ and $H=-\beta$, so case (i) of Remark~\ref{rem:relax} applies. For $0\leq s\leq v\leq T$, write $\Phi_{s,v}=\exp(\int_s^v\rho_r dr)$ and set
\begin{equation*}
	K_s=\argmin_{a\in\R_+^k}\left\{\frac{1}{2}|D_sa|^2-B_s^\top a\right\},
	\qquad \Lambda_{s,v}=\int_s^v B_r^\top K_r dr.
\end{equation*}
\begin{proposition}
	For $s\in[0,T]$ and $\nu\in\mathcal P_2(\R)$ with nonnegative mean, the threshold $h=\zeta(s,\nu)$ is the unique solution of
	\begin{equation}\label{eq:mv-threshold}
		h=\int_{\R}x\,\nu(dx)+\frac{\beta}{\alpha\Phi_{s,T}}
		+(1-e^{-\Lambda_{s,T}})\int_{\R}(h-x)^+\,\nu(dx).
	\end{equation}
	The unique optimal portfolio is $u_s^*=K_s(\zeta(s,\mathbb P_{X_s^*})-X_s^*)^+$, $ds d\mathbb P$-a.e., where $X^*$ is the corresponding wealth process. With $h=\zeta(t,\mathbb P_\xi)$, the value is
	\begin{equation}\label{eq:mv-value}
		\begin{aligned}
			V(t,\xi)&=\frac{\alpha}{2}\Phi_{t,T}^2
			\E\left[\bigl((\xi-h)^+\bigr)^2+e^{-\Lambda_{t,T}}\bigl((h-\xi)^+\bigr)^2\right]-\beta\Phi_{t,T}h+\frac{\beta^2}{2\alpha}.
		\end{aligned}
	\end{equation}
\end{proposition}

\begin{proof}
	Write $h=z_t$ and $m_s=\E[X_s^*]$. Since $\lambda=0$, \eqref{eq:mf-system} gives $z_s=\Phi_{t,s}h$ and $z_T=m_T+\frac{\beta}{\alpha}$. Solving for $\ell$ and integrating $\dot m_s=\rho_sm_s+B_s^\top K_s\ell_s$ yields
	\begin{equation*}
		\begin{aligned}
			\ell_s&=\Phi_{t,s}e^{-\Lambda_{t,s}}\E[(h-\xi)^+],\quad
			m_T=\Phi_{t,T}\left(\E[\xi]+(1-e^{-\Lambda_{t,T}})\E[(h-\xi)^+]\right).
		\end{aligned}
	\end{equation*}
	Substitution into $\Phi_{t,T}h=m_T+\frac{\beta}{\alpha}$ gives \eqref{eq:mv-threshold} at $(t,\mathbb P_\xi)$. The same calculation applies at $(s,\nu)$. The right-hand side of \eqref{eq:mv-threshold} is Lipschitz in $h$ with constant at most $1-e^{-\Lambda_{s,T}}<1$, so the solution is unique. The feedback representation follows from Theorem~\ref{thm:mf-feedback}. For the value function, we have $P_t=\alpha\Phi_{t,T}^2e^{-\Lambda_{t,T}}$, $\gamma=-\alpha z_T$ and $m_T=z_T-\frac{\beta}{\alpha}$. Substituting these identities into the value formulas in Theorems~\ref{thm:aux-optimal} and~\ref{thm:mf-solution} gives \eqref{eq:mv-value}.
\end{proof}

The threshold $z_s$ is the amount that would grow to the terminal benchmark $z_T$ if held in the bond from $s$ to $T$. Indeed, along the optimal wealth process,
\begin{equation*}
	z_T=\E[X_T^*]+\frac{\beta}{\alpha},\qquad
	z_s=\frac{z_T}{\Phi_{s,T}}.
\end{equation*}
When $X_s^*\geq z_s$, the optimal portfolio holds only the bond, which yields terminal wealth at least $z_T$. When $X_s^*<z_s$, the optimal amount invested in stock $i$ is $K_s^i(z_s-X_s^*)$, proportional to the wealth shortfall.

For deterministic initial wealth $\xi=x$, \eqref{eq:mv-threshold} gives
$z_t=x+\frac{\beta}{\alpha\Phi_{t,T}}e^{\Lambda_{t,T}}>x$.
Using $m_T=\Phi_{t,T}z_t-\frac{\beta}{\alpha}$ and
$\operatorname{Var}(X_T^*)=\frac{2}{\alpha}\bigl(V(t,x)+\beta m_T\bigr)$ together with \eqref{eq:mv-value}, we obtain
\begin{equation*}
	\E[X_T^*]=\Phi_{t,T}x+\frac{\beta}{\alpha}(e^{\Lambda_{t,T}}-1),\qquad
	\operatorname{Var}(X_T^*)=\left(\frac{\beta}{\alpha}\right)^2(e^{\Lambda_{t,T}}-1).
\end{equation*}
Varying $\frac{\beta}{\alpha}$ gives every terminal mean $M>\Phi_{t,T}x$. For a fixed mean $M$, minimizing the objective amounts to minimizing the variance. Eliminating $\frac{\beta}{\alpha}$ therefore gives the no-shorting efficient frontier obtained by Li, Zhou and Lim \cite{LZL2002},
\begin{equation*}
	\min_{\substack{u\in\mathcal U^\Gamma_{t,T}\\ \E[X_T^u]=M}}\operatorname{Var}(X_T^u)
	=\frac{(M-\Phi_{t,T}x)^2}{e^{\Lambda_{t,T}}-1},\qquad M\geq\Phi_{t,T}x.
\end{equation*}
The endpoint $M=\Phi_{t,T}x$ is attained by holding only the bond.

For random initial wealth $\xi$, the investor observes $\xi$ at time $t$ and the same threshold applies to all its realizations. Let $h=z_t=\zeta(t,\mathbb P_\xi)$ and let
\begin{equation*}
	h_0=\E[\xi]+\frac{\beta}{\alpha\Phi_{t,T}}e^{\Lambda_{t,T}}
\end{equation*}
be the initial threshold for deterministic wealth equal to $\E[\xi]$. Rewriting \eqref{eq:mv-threshold} gives
\begin{equation*}
	h-h_0=(e^{\Lambda_{t,T}}-1)\E\left[(\xi-h)^+\right].
\end{equation*}
Thus $h\geq h_0$. If $\xi\leq h_0$ almost surely, then $h_0$ solves the equation and uniqueness gives $h=h_0$. If $\mathbb P(\xi>h_0)>0$, then the right-hand side is strictly positive at $h=h_0$, so $h>h_0$. In this case, at any observed wealth $x<h_0$, the higher threshold increases the stock holdings by $K_t(h-h_0)$ relative to the rule with threshold $h_0$.

With unrestricted stock positions, the mean and variance of initial wealth suffice to determine the optimal feedback rule, whereas under the no-shorting constraint these two moments are generally insufficient because the threshold depends on $\E\left[(\xi-h)^+\right]$.

\end{document}